%% file: main.tex
\documentclass{aomart}
\doinumber{}
\copyrightnote{}
\fancypagestyle{firstpage}{\fancyhf{}\cfoot{\footnotesize\thepage}}
\makeatletter
\renewcommand{\enddoc@text}{}
\makeatother
\usepackage{amsmath,amssymb,mathtools}
\usepackage{tikz}
\usetikzlibrary{arrows.meta,positioning}
\newtheorem{theorem}{Theorem}[section]
\newtheorem{lemma}[theorem]{Lemma}
\newtheorem{proposition}[theorem]{Proposition}
\newtheorem{corollary}[theorem]{Corollary}
\theoremstyle{remark}
\newtheorem{remark}[theorem]{Remark}
\newcommand{\R}{\mathbb R}
\newcommand{\Z}{\mathbb Z}
\newcommand{\C}{\mathbb C}
\newcommand{\Sp}{\operatorname{Sp}}
\newcommand{\vol}{\operatorname{vol}}
\newcommand{\diam}{\operatorname{diam}}
\newcommand{\dGH}{d_{\mathrm{GH}}}

\newcommand{\Ree}{\operatorname{Re}}
\newcommand{\Imm}{\operatorname{Im}}
\newcommand{\av}[1]{\langle #1\rangle}

\newcommand{\ip}[2]{\langle #1,#2\rangle}
\newcommand{\Lop}{\mathcal L}
\newcommand{\dd}{\mathrm d}
\numberwithin{equation}{section}
\title[Geometric deformations and topology]{Geometric deformations and topology in positive sectional curvature}
\author{Sadeeb Simon Ottenburger}
\begin{document}
\begin{abstract}
Let $L^{a,b}$ denote the total space of the principal circle bundle over $S^2\times S^2$ with first Chern class $ax+by$, where $x,y$ are the generators from the two factors. We construct metrics of strictly positive sectional curvature on $L^{a,b}$ for all integers $a,b$ with $ab\ne0$. Together with the topology of these manifolds, this gives a negative answer to Yau's finiteness question in dimension five, even within a fixed simple and tangential homotopy type. For each fixed integer $r>1$ relatively prime to six, the family $M_k=L^{r,(1+kr)r}$, $k=0,1,2,\ldots$, consists of pairwise non-homeomorphic manifolds admitting positively curved metrics with uniformly bounded sectional curvature and diameter, collapsing to a fixed product of round spheres. Both the volume and the Gromov--Hausdorff distance to the limit are $O((k+1)^{-1})$ as $k\to\infty$. Further consequences include infinitely many topologically inequivalent free cyclic actions on $S^2\times S^3$, each preserving a suitable positively curved metric, and infinitely many pairwise non-homeomorphic positively curved souls on a single open eight-manifold. The construction combines Cheeger deformation with Codazzi interpolation, a second-order curvature correction and control of the first curvature variation near the zero planes, uniform to leading order in the fiber scale.
\end{abstract}
\maketitle
\input{sections/01-introduction}
\input{sections/02-topology}
\input{sections/03-background}
\input{sections/04-variation}
\input{sections/05-harmonics}
\input{sections/06-cylinder}
\input{sections/07-realization}
\input{sections/08-positivity}
\input{sections/09-consequences}
\section*{Formal verification}
The supplementary Lean~4 development (V33, hybrid version) verifies algebraic and analytic statements in the explicit coordinate model used in Sections~\ref{sec:background}--\ref{sec:positivity}. These include the polynomial boundary lifts, Codazzi interpolation and moment redistribution, local tensor formulas, curvature estimates and uniform parameter choices. It also checks the algebraic freeness and orbit normalization of the combined group action, the basis-change identity for the modeled curvature numerator, and the final conditional positivity argument. The principal declarations are \texttt{b31\_30a\_model\_controls}, \texttt{b32\_actual\_flag\_positive\_iff}, and \texttt{b33\_conditional\_global\_completion}. The accompanying proof-check log reports 1770 axiom queries, no errors and no \texttt{sorryAx} dependencies among the queried declarations; their reported axiom dependencies are contained in \texttt{propext}, \texttt{Classical.choice} and \texttt{Quot.sound}.

The final formal implication retains the hypothesis \texttt{b33GeometryBridge}. This includes the identification of the modeled curvature with intrinsic curvature and the coverage of tangent two-planes. The smooth quotient and tensor realization, the application of the classical Riemannian submersion and curvature formulas, and the topological and quantitative consequences rely on the classical arguments in the paper. The accompanying geometric bridge notes are explanatory text, not kernel-checked declarations. Thus the formal development is supplementary to the classical proof; it is not an intrinsic formalization of Theorem~\ref{thm:main}.
\section*{Use of AI tools}
The present work grew out of my earlier research on the topology and nonnegative sectional curvature of $L^{a,b}$ and my idea of addressing Yau's finiteness question by exploiting the different differential-topological and geometric descriptions of these manifolds. My contributions to the development of the proof included mathematical concepts, technical constructions, the identification and analysis of geometric and topological obstructions, and successive refinements of the mathematical arguments.
ChatGPT served as a supporting tool in the development, analysis and formulation of mathematical arguments, particularly in connection with the analytic constructions, their geometric realization, the curvature estimates and the quantitative geometric consequences (Sections~\ref{sec:harmonics}--\ref{sec:consequences}). Additional assistance concerned the organization of the manuscript and the identification of relevant literature.
I take full responsibility for the mathematical content and the accuracy of the references.
\bibliographystyle{aomplain}
\bibliography{references}
\end{document}

%% file: sections/01-introduction.tex
\section{Introduction and main results}\label{sec:intro}
The relation between bounds on sectional curvature and the topology of closed manifolds is a central problem in Riemannian geometry. Cheeger's finiteness theorem \cite{CheegerFin} shows the importance of a lower volume bound when curvature and diameter are bounded. In the absence of such a bound, the situation is different. Yau's finiteness question \cite[Problem 11]{Yau93}, in the formulation recalled in \cite[Introduction]{KPT}, asks whether a given homotopy type contains only finitely many diffeomorphism types of closed manifolds admitting positive sectional curvature.

If positive sectional curvature is replaced by nonnegative sectional curvature, examples with infinitely many diffeomorphism types in a fixed homotopy type have long been known; see the sphere-bundle constructions of Grove and Ziller \cite{GZ} and the discussion in \cite{KPT}. Kapovitch, Petrunin and Tuschmann \cite[Questions 1.1 and 1.3]{KPT} asked for finiteness within a homotopy type under common lower and upper sectional curvature bounds and a common upper diameter bound. Their Theorem A gives counterexamples in the nonnegative case in dimensions at least ten, even among simply connected manifolds with positive Ricci curvature. In dimension five the author obtained such examples in a class of homogeneous spaces \cite[Theorem 1 and Corollary 18 in the arXiv version]{Ot1}. These examples have the same simple and tangential homotopy type. The purpose of the present work is to investigate strict positivity of sectional curvature in this class.

Let $x,y$ denote the pullbacks of the positive integral generators of the second cohomology groups of the two sphere factors. For integers $a,b$, let $L^{a,b}$ be the total space of the principal $S^1$-bundle over $S^2\times S^2$ classified by $ax+by$. These manifolds are homogeneous spaces of $\Sp(1)\times\Sp(1)\times S^1$ and, for $a\ne0$, are also bundles over $S^2$ with three-dimensional lens-space fiber. Section~\ref{sec:topology} explains the equivalence of these descriptions. The author's earlier work distinguishes the homeomorphism types within certain simple and tangential homotopy types \cite{Ot1} and studies their normal invariants and the topology of associated open manifolds \cite{Ot2}. The new ingredient here is a geometric deformation on the prescribed circle bundles, which realizes strict positivity of sectional curvature in these topological families.

\begin{theorem}\label{thm:main}
If $ab\ne0$, the manifold $L^{a,b}$ admits a Riemannian metric of strictly positive sectional curvature.
\end{theorem}

Recent preprints of Brendle and Hung \cite{BH}, Cavenaghi, Georgiev and Speran\c{c}a \cite{CGS}, and Burago and Qiu \cite{BQ} address positivity and perturbations of Cheeger-deformed or product metrics on $S^2\times S^2$. The problem here concerns the geometry and differential topology of the five-dimensional total spaces. For primitive Chern class the total space is diffeomorphic to $S^2\times S^3$. Guo, Fang and Lu \cite{GFL} have proposed a positively curved metric on this manifold using a fiber-dependent variation of a Cheeger-type background. The present argument does not use their existence theorem. Its objective is positivity on the prescribed circle bundles for arbitrary nonzero Chern coefficients, not merely on their simply connected covers: a metric on the cover need not be invariant under a prescribed deck action. The differing Chern numbers on the diagonal and antidiagonal of the base lead to two equivariance conditions, which we accommodate by polynomial lifts, Codazzi interpolation and a second-order correction.

Fix an integer $r>1$ relatively prime to six and set
\begin{equation}\label{eq:family}
M_k=L^{r,(1+kr)r},\qquad k\ge0.
\end{equation}
The homotopy equivalences and the distinction of homeomorphism types of these manifolds are the topological results of \cite{Ot1}. Our first application is as follows.
\begin{corollary}[Yau's finiteness question]\label{cor:yau}
In dimension five there are infinitely many diffeomorphism types of closed manifolds admitting positive sectional curvature within a fixed homotopy type. Indeed, the manifolds in \eqref{eq:family} are simply and tangentially homotopy equivalent, have fundamental group $\Z/r$, and are pairwise non-homeomorphic.
\end{corollary}

The quantitative version of the construction provides more than is required for this conclusion.
\begin{theorem}\label{thm:quantintro}
For each $r$ as above there are metrics $g_k$ on $M_k$ and constants $D,V,A>0$, independent of $k$, such that
\begin{equation}\label{eq:boundsintro}
0<\sec_{g_k}\le1,\qquad \diam(M_k,g_k)\le D.
\end{equation}
Writing $g_B$ for the product of the unit round metrics, these metrics can be chosen to satisfy
\[
\vol(M_k,g_k)\le\frac{V}{k+1},\qquad
\dGH((M_k,g_k),(S^2\times S^2,38g_B))\le\frac{A}{k+1}.
\]
Equivalently, before the common rescaling $g_k=38\widetilde g_k$, the metrics $\widetilde g_k$ collapse to $(S^2\times S^2,g_B)$ with the same upper rates.
\end{theorem}

Thus the examples strengthen the negative answer to the nonnegative case of the questions in \cite{KPT} by requiring strict positivity at every point of each manifold. There is no common strictly positive lower bound for sectional curvature in this sequence. In particular we do not claim a negative answer to the separate case of Question 1.1 of \cite{KPT} with a prescribed positive lower curvature bound, or to the restriction of Yau's question to simply connected manifolds. The spaces in \eqref{eq:family} admit transitive smooth actions, but the positively curved metrics need not be invariant under those actions.

\begin{corollary}\label{cor:actionsintro}
For each $r>1$ relatively prime to six, $S^2\times S^3$ admits infinitely many pairwise topologically inequivalent free smooth actions of $\Z/r$. Each transformation is isotopic to the identity and each action preserves a suitable metric of positive sectional curvature.
\end{corollary}
\begin{corollary}\label{cor:soulsintro}
For each such $r$, the open manifold $L^{r,r}\times\R^3$ admits infinitely many complete metrics of nonnegative sectional curvature with pairwise non-homeomorphic souls of positive sectional curvature and trivial normal bundle of rank three. The ambient sectional curvatures and the diameters of the souls can be bounded uniformly.
\end{corollary}
The latter conclusion strengthens the codimension-three construction in \cite{Ot1}; the corresponding simple homotopy equivalences with trivial normal invariant are supplied by \cite{Ot2}. For positively curved non-homeomorphic souls in other settings see \cite{GAZ}. The proofs are given in Section~\ref{sec:consequences}, which also gives infinitely many connected components in the moduli space of complete nonnegatively curved metrics on this open manifold in the uniform smooth topology (Corollary~\ref{cor:moduli}), and infinitely many pairwise non-homothetic positively curved metrics on $S^2\times S^3$ (Corollary~\ref{cor:nonhomothetic}).

\subsection{Outline of the proof}
We first explain the geometric difficulty. A circle-bundle metric obtained from the product of the round metrics on the base has zero sectional curvature on horizontal planes whose projections have one direction in each sphere. A Cheeger deformation \cite{Cheeger,Mueter,Ziller,AB} with respect to the diagonal action of $\Sp(1)$ reduces the collection of zero-curvature planes without introducing negative curvature. We denote the resulting metric by $g_0$; its two parameters are the Cheeger parameter $t>0$ and the fiber scale $\varepsilon>0$.

Identify the sphere with the unit imaginary quaternions. At a base point $(p,q)$, the remaining zero planes project to the tangent planes of the product of a common great circle with itself. For $p\ne\pm q$ that great circle is uniquely determined. Moving the two points along it, with a prescribed order of their angular separation, gives a cylinder of parameters: one coordinate is their mean longitude, the other is half their relative angle with a fixed normalization. Its two boundary circles lie over the diagonal $\Delta_+=\{(p,p)\}$ and the antidiagonal $\Delta_-=\{(p,-p)\}$. On these two spheres the circle bundle has Chern numbers $a+b$ and $a-b$. At either sphere the great circle is no longer uniquely determined. This accounts both for the compatibility of the boundary data and for the separate smooth extension argument. Section~\ref{sec:background} gives the precise description of the zero planes and the cylinder coordinates.

We seek two symmetric tensors $H,Q$ that vanish on vertical arguments and consider the family
\begin{equation}\label{eq:familymetricintro}
g_s=g_0+sH+s^2\varepsilon^{-2}Q.
\end{equation}
For small $s$, this is a metric. The tensors will be chosen before $\varepsilon$. In the longitudinal coordinates $(x,\rho)$ of a cylinder the linear curvature operator is
\[
\Lop(F)=-\tfrac12(\partial_\rho^2F_{11}+\partial_x^2F_{22}-2\partial_x\partial_\rho F_{12}).
\]
We impose the flat Codazzi equations on the longitudinal components of $H$, so that $\Lop(H)=0$. This makes the first variation of curvature vanish on the original zero planes. If $\varphi$ denotes the coordinate in the circle fiber, the vertical part of the second variation produces a determinant term. The condition we seek on the two tensors is
\begin{equation}\label{eq:targetintro}
\Lop(Q)-\tfrac14\det(\partial_\varphi H)>0
\end{equation}
on every cylinder, with a common strictly positive bound for fixed $a,b,t$. Section~\ref{sec:variation} derives the expression from the curvature formula; it is not an assumption about the sign of a general second variation.

The construction of $H$ and $Q$ is the main analytic step. Fiber-dependent boundary functions must satisfy different equivariance conditions at $\Delta_+$ and $\Delta_-$. We use two Fourier weights with compatible angular averages, obtained from polynomial functions on $\Sp(1)$ (Section~\ref{sec:harmonics}). A Hessian potential then interpolates the end data while preserving the Codazzi equations. The determinant need not have the desired sign pointwise, but its angular average has two controllable radial moments. These are precisely the moments required to change it by a second derivative of a tensor supported away from the boundary. An additional tensor, defined on the entire base, gives positivity near the boundary without changing the moments. Section~\ref{sec:cylinder} constructs the two tensors on the cylinders, and Section~\ref{sec:realization} realizes them smoothly on $L^{a,b}$, including over $\Delta_\pm$.

It remains to pass from positivity on the original zero planes to positivity on all planes. This is not a consequence of the second variation on the zero set alone. If $d$ measures the deviation of a nearly flat plane from a suitably normalized zero plane, we prove estimates of the form
\[
R_0\ge d^2/K,\qquad |\partial_s R_s|_{s=0}\le C d+M_\varepsilon d^2,
\]
for its curvature numerator. The constants $K,C$ do not depend on $\varepsilon$. On the zero planes the coefficient of $s^2$ is bounded below by $\gamma\varepsilon^{-2}-M$, with $\gamma>0$ and $M$ independent of $\varepsilon$. Consequently one can choose $\varepsilon$ first so that the second-order term dominates the possible linear decrease, and then choose $s\ne0$ sufficiently small to absorb the quadratic error. The complementary planes have a uniform positive lower bound for the background numerator, for fixed $\varepsilon$. Section~\ref{sec:positivity} gives this argument without assuming that the zero-plane locus is a smooth submanifold.

The freedom in the choice of $t$ and $\varepsilon$ is also what yields the quantitative conclusions. The metrics $g_0$ have explicit uniform geometric bounds and are in the smooth closure of the positive metrics constructed above. The proof of Theorem~\ref{thm:quantintro} uses this stronger deformation statement, not just Theorem~\ref{thm:main}.

%% file: sections/02-topology.tex
\section{The manifolds \texorpdfstring{$L^{a,b}$}{L(a,b)}}\label{sec:topology}
We record three descriptions of the same smooth manifolds. The first specifies their topology, the second is useful for constructing metrics by Riemannian submersions, and the third relates them to lens-space bundles and to the earlier classification results. We use the classification of principal circle bundles by their first Chern class and the associated-bundle construction, as in \cite{KN1,MS}.

Write $G=\Sp(1)$, identify $S^2$ with the unit imaginary quaternions, and write $S^1=\{e^{i\alpha}:\alpha\in\R\}\subset G$. The Hopf map is $h(q)=-qiq^{-1}$. With the sphere oriented by its outward normal, the real connection form $(q^{-1}\dd q)_i$ has curvature equal to half its pulled-back unit area form (the normalization is verified in Section~\ref{sec:background}). Let $P=L^{a,b}$ and $\pi:P\to B=S^2\times S^2$.

\begin{proposition}\label{prop:descriptions}
With the above Chern generators, the following descriptions hold.
\begin{enumerate}
\item $P$ is the principal circle bundle with $c_1(P)=ax+by$.
\item $P$ is the quotient of $G\times G\times S^1$ by the free right action
\begin{equation}\label{eq:torusaction}
(q_1,q_2,z)\cdot(\alpha,\beta)=(q_1\alpha,q_2\beta,\alpha^{-a}\beta^{-b}z).
\end{equation}
In particular $P$ is homogeneous under the left action of $G\times G\times S^1$.
\item For $a\ne0$, $P$ is the total space of the $L^3_{|a|}$-bundle over the second sphere whose clutching map acts on the lens-space fiber by the residual circle action with weight $b$.
\end{enumerate}
\end{proposition}
\begin{proof}
The first two Hopf maps identify the orbit space of their product action with $B$. The bundle associated to their product by the character $(\alpha,\beta)\mapsto\alpha^a\beta^b$ has the quotient description \eqref{eq:torusaction}. The additivity of the first Chern class under tensor product gives $ax+by$. The action is free since its first two factors are free. Its image is a closed two-torus in the product group, so left multiplication on the quotient is transitive.

For the third description, first take the quotient of $G\times S^1$ by $(q,z)\cdot\alpha=(q\alpha,\alpha^{-a}z)$. It is the circle bundle over $S^2$ of Chern number $a$ and is diffeomorphic to $G/\mu_{|a|}$, where $\mu_{|a|}$ is the subgroup of order $|a|$ of the Hopf circle. Indeed, the map $q\mapsto[q,1]$ is surjective, and two such points agree exactly when their quotient belongs to this subgroup. The induced map is a smooth diffeomorphism by local trivialization. This is the classical lens space $L^3(|a|,1)$, up to orientation. The second Hopf bundle then associates this lens-space fiber by the action $\beta\mapsto(z\mapsto\beta^b z)$ of its structure circle. Taking Hopf sections over the two hemispheres of the second sphere gives the clutching map $\zeta\mapsto (v\mapsto v\cdot\zeta^b)$, where the residual circle of the lens bundle is used. This convention chooses the equatorial transition of the Hopf bundle of degree one; reversing the equatorial convention inverts the map. This is the lens-bundle description of \cite[Introduction]{Ot2} (also \cite[Introduction]{Ot1}).
\end{proof}

The word homogeneous below refers to the smooth transitive action in Proposition~\ref{prop:descriptions}, not to the invariance of the final positively curved metric. In particular the proposition does not assert existence of a homogeneous positively curved metric.

\begin{lemma}\label{lem:cover}
If $(a,b)\ne(0,0)$ and $r=\gcd(|a|,|b|)$, then $\pi_1(L^{a,b})\cong\Z/r$. The universal cover is $L^{a/r,b/r}\cong S^2\times S^3$, with deck group the subgroup of order $r$ of the principal circle action on the covering space.
\end{lemma}
\begin{proof}
The homotopy exact sequence of the circle bundle contains the boundary map $\pi_2(B)\to\pi_1(S^1)$ given by evaluation of its first Chern class, up to the common orientation convention. Its image is the subgroup $r\Z$, since in the two sphere generators the evaluations are $a,b$. The base is simply connected, so the fundamental group is $\Z/r$.

In local circle coordinates the map on fibers $z\mapsto z^r$ multiplies the transition functions to their $r$th powers. Hence taking the quotient of the bundle with primitive Chern class $(a/r)x+(b/r)y$ by its order-$r$ subgroup gives the original bundle, and the quotient map is a smooth covering. The covering manifold is simply connected by the same exact sequence. The classification of circle bundles over simply connected four-manifolds \cite{DL} identifies this spin manifold with $S^2\times S^3$: the rank of the second cohomology of the total space is one by the Gysin sequence, and $TP\cong\pi^*TB\oplus\R$ gives $w_2(P)=0$. This proves the claimed identification.
\end{proof}

We will use two other topological facts only at the end of the paper. For the family \eqref{eq:family}, the simple and tangential homotopy equivalences and the pairwise distinct homeomorphism types follow from \cite[Theorem 1 in the arXiv version]{Ot1}. Moreover, the homotopy equivalences may be chosen with trivial normal invariant \cite[Corollary 19]{Ot2}, and $M_k\times\R^3$ are mutually diffeomorphic \cite[Remark 17 in the arXiv version]{Ot1}. These are external topological results, not consequences of the deformation argument.

%% file: sections/03-background.tex
\section{The initial metrics and their zero-curvature planes}\label{sec:background}
In this section we construct nonnegatively curved metrics on $P$ and describe their zero-curvature planes. The description will determine the domains on which we construct the deformation tensors. We distinguish the fiber scale $\varepsilon$ from the Cheeger parameter $t$ and from the final deformation parameter $s$.

\subsection{Circle-bundle metrics}
Let $g_B$ be the product of the two unit round metrics and let $\omega_1,\omega_2$ be the pullbacks of their oriented area forms under the two projections of $B$. Each area form integrates to $4\pi$ on its own sphere; hence $[\omega_1/(4\pi)]=x$ and $[\omega_2/(4\pi)]=y$ in real cohomology. Write $V_p=\left.\frac{\dd}{\dd\varphi}\right|_0(p\cdot e^{i\varphi})$ for the fundamental vector field of the principal circle action. Its flow has period $2\pi$. A real principal connection is an invariant one-form $\theta$ on $P$ with $\theta(V)=1$; the horizontal space is $\ker\theta$. Its curvature $\dd\theta$ is the pullback of a closed two-form $\Omega$ on $B$, and for horizontal fields $X,Y$ one has $\theta([X,Y])=-\Omega(\dd\pi X,\dd\pi Y)$. We use the Chern class convention $[\Omega/(2\pi)]=c_1(P)$ in real cohomology \cite[Vol.~I, Ch.~II; Vol.~II, Ch.~XII]{KN1,KN2}.

Choose
\begin{equation}\label{eq:omega}
\Omega=\tfrac12(a\omega_1+b\omega_2),\qquad \dd\theta=\pi^*\Omega.
\end{equation}
Such a connection exists: an arbitrary connection $\theta'$ has curvature $\pi^*\Omega'$ in the same de Rham class, so $\Omega-\Omega'=\dd\alpha$ for some one-form $\alpha$ on $B$, and $\theta=\theta'+\pi^*\alpha$ has the required curvature. Alternatively, the Hopf connections below give it explicitly. Set
\begin{equation}\label{eq:connectionmetric}
g_\varepsilon=\pi^*g_B+\varepsilon^2\theta^2,
\end{equation}
where $\theta^2=\theta\otimes\theta$. This form is positive definite: on $\ker\theta$, the projection is an isometry onto $TB$, and the complementary direction $V$ has squared length $\varepsilon^2$. The fibers are geodesic circles of length $2\pi\varepsilon$, since $V$ is a Killing field of constant length and $\nabla_VV=-\tfrac12\operatorname{grad}|V|^2=0$. Let $U_0=V/\varepsilon$ be the vertical unit field.

Throughout we use $R(X,Y)Z=\nabla_X\nabla_YZ-\nabla_Y\nabla_XZ-\nabla_{[X,Y]}Z$ and $R(X,Y,Z,W)=g(R(X,Y)Z,W)$. For linearly independent $X,Y$ the sectional curvature is $R(X,Y,Y,X)/(g(X,X)g(Y,Y)-g(X,Y)^2)$. We use the numerator for comparisons in a changing metric.

\begin{lemma}\label{lem:connection}
If $\varepsilon^2(a^2+b^2)\le1$, then $g_\varepsilon$ has nonnegative sectional curvature. If $ab\ne0$, all planes spanned by $U_0$ and a nonzero horizontal vector have positive sectional curvature. Horizontal planes of zero curvature nevertheless exist.
\end{lemma}
\begin{proof}
Identify horizontal fields with their projections when evaluating base forms. O'Neill's formulas \cite{ONeill}, or the connection metric formulas in \cite{STT}, give
\begin{align}
R_{g_\varepsilon}(X,Y,Y,X)&=R_B(X,Y,Y,X)-\tfrac34\varepsilon^2\Omega(X,Y)^2,\label{eq:oneillbase}\\
R_{g_\varepsilon}(X,U_0,U_0,X)&=\tfrac14\varepsilon^2|\iota_X\Omega|^2,\label{eq:mixedbase}
\end{align}
where $\iota_X\Omega$ is the one-form $Y\mapsto\Omega(X,Y)$ and the norm is taken on $B$. The components with one vertical and three horizontal arguments vanish because $\Omega$ is parallel on the product of oriented round spheres: the one-vertical curvature terms of a constant-length connection metric are covariant derivatives of $\Omega$ (cf. \cite{STT}).

Write $A_i=\omega_i(X,Y)$. The product curvature numerator is $A_1^2+A_2^2$ and $\Omega(X,Y)^2\le(a^2+b^2)(A_1^2+A_2^2)/4$. Thus \eqref{eq:oneillbase} is nonnegative. Every two-plane has a basis of the form $X,Y+cU_0$ with $X,Y$ horizontal; the numerator is the sum of the horizontal numerator and $c^2$ times \eqref{eq:mixedbase}. Since $\Omega$ is nondegenerate for $ab\ne0$, the mixed numerator is positive for $X\ne0$. Taking $X$ in the first sphere and $Y$ in the second gives $A_1=A_2=0$ and a horizontal zero plane.
\end{proof}
The zero planes in Lemma~\ref{lem:connection} are too numerous for the interpolation we use below. We therefore change the metric by a Cheeger deformation, which retains nonnegative curvature and makes the zero planes particularly explicit. The initial connection metric will also be useful in the collapse estimates.

\subsection{Two Riemannian submersions}
Equip $G=\Sp(1)$ with the round metric of radius two. In spatial angular coordinates $U=2\,\dd q\,q^{-1}$ the squared norm is $|U|^2$. The imaginary quaternion commutator is twice the Euclidean cross product. The Hopf map $p=-qiq^{-1}$ has differential $U\mapsto U\times p$, and is a Riemannian submersion onto the unit sphere: on the orthogonal complement of $p$ this differential is an isometry. The vertical form $(q^{-1}\dd q)_i$ has norm $1/2$. By the Maurer--Cartan equation its exterior derivative on quaternion tangent vectors $j/2,k/2$ at the identity (spatial angular velocities $j,k$) equals $-1/2$; the projected oriented area of their images is $-1$. Invariance gives curvature equal to one half the pulled-back area form everywhere.

Give the circle in \eqref{eq:torusaction} the metric $r_0^2\dd\varphi^2$ with $r_0>0$. The quotient of the product metric has connection
\[
\theta_0=\dd\varphi+a(q_1^{-1}\dd q_1)_i+b(q_2^{-1}\dd q_2)_i.
\]
This form is invariant under the torus action, annihilates its orbit directions and has value one on the residual circle generator; it therefore descends to the connection in \eqref{eq:omega}. To compute the metric, pull back a covector written as $\eta+v\theta_0$ where $\eta$ is a base covector. The horizontal Hopf covectors are orthogonal to the two Hopf connection forms. The squared norm of the pulled-back covector is
\[
|\eta|^2+v^2(r_0^{-2}+(a^2+b^2)/4).
\]
Since the quotient map is a Riemannian submersion, this is the dual metric. Inverting gives \eqref{eq:connectionmetric} with $\theta=\theta_0$ and
\begin{equation}\label{eq:epsradius}
\varepsilon^{-2}=r_0^{-2}+(a^2+b^2)/4.
\end{equation}
In particular $\varepsilon$ can be taken arbitrarily small for fixed $a,b$.

The diagonal left action of $G$ on the first two factors descends to an isometric action on $(P,g_\varepsilon)$. Its Cheeger deformation with parameter $t>0$ is the quotient of $(P\times G,g_\varepsilon\oplus t^{-1}g_G)$ by $(p,g)\mapsto g^{-1}p$; equivalently the diagonal left action on both factors is divided out. This is the standard construction of \cite{Cheeger,Mueter,Ziller,AB}. The parameter $t$ shrinks orbit directions, with the original metric recovered in the limit $t\downarrow0$. More precisely an orbit-tensor eigenvalue $\lambda$ contributes a metric factor $(1+t\lambda)^{-1}$, and the orthogonal directions are unchanged. Combining both submersions gives the quotient of
\[
G\times G\times S^1_{r_0}\times G_{1/t}
\]
by the commuting torus and diagonal left actions; the map to $P$ is
\[(q_1,q_2,z,g)\longmapsto[g^{-1}q_1,g^{-1}q_2,z].\] Here the fourth factor has metric $t^{-1}g_G$. The combined action is free since its diagonal component must fix the fourth coordinate and the remaining torus action is free. We denote the induced metric by $g_0$, keeping $t,\varepsilon$ implicit. Both submersions have nonnegative curvature by O'Neill's horizontal curvature formula.

\subsection{The metric in the circle-bundle splitting}\label{subsec:blocks}
For $(p,q)\in B$ write $A:\R^3\to T_{(p,q)}B$ for $A\xi=(\xi\times p,\xi\times q)$ and set
\[
\mu=\tfrac12(ap+bq),\qquad A^*X=p\times X_1+q\times X_2,\qquad B_t=(1+tA^*A)^{-1}.
\]
The adjoints use the product round metric and the Euclidean metric. In the $\theta_0$ splitting the action vector associated to $\xi$ has components $(A\xi,-\ip\mu\xi)$: at $q_i$ the angular velocity is $\xi$, and $(q_i^{-1}\dd q_i)_i=-\ip{p_i}{\xi}/2$. On covectors the quotient differential adds $t$ times the squared norm of the dual of the action map. Consequently the cometric has block matrix
\[
\begin{pmatrix}1+tAA^*&-tA\mu\\-t\mu^TA^*&\varepsilon^{-2}+t|\mu|^2\end{pmatrix}.
\]
The Schur complement of $1+tAA^*$ is $\varepsilon^{-2}+t|\mu|^2-t^2\ip{\mu}{A^*(1+tAA^*)^{-1}A\mu}=\varepsilon^{-2}+t\ip\mu{B_t\mu}$. Inversion gives
\begin{equation}\label{eq:blocks}
\begin{split}
g_0&=b_t+\ell\theta_t^2,\qquad b_t=(1+tAA^*)^{-1},\\
\theta_t&=\theta_0+t\ip{AB_t\mu}{\,\cdot\,},\qquad
\ell=(\varepsilon^{-2}+\beta_t)^{-1},\quad\beta_t=t\ip\mu{B_t\mu}.
\end{split}
\end{equation}
We regard the symmetric endomorphism $b_t$ as a metric on $B$ using $g_B$, and suppress pullbacks in this notation. In particular $b_t,\theta_t,\beta_t$ are independent of $\varepsilon$, and
\begin{equation}\label{eq:ell}
0<\ell\le\varepsilon^2,\qquad \dd\ell=-\ell^2\dd\beta_t.
\end{equation}
The inverse vertical metric entry $\ell^{-1}$ will give a large second-order term. The derivative identity in \eqref{eq:ell} will allow us to control the first variation in spite of this large inverse entry.

\subsection{Horizontal lifts and curvature}
At a representative $(q_1,q_2,z,1)$ let a tangent vector of the product have velocities $(U,V',Z,W)$ in the first, second, circle and fourth factors, respectively, in angular coordinates, with $Z=\dd\varphi$. In the remainder of this section write $V'$ as $V_2$ to avoid confusing it with the circle generator. The squared product norm is $|U|^2+|V_2|^2+r_0^2Z^2+t^{-1}|W|^2$. The torus generators are $(-2p,0,-a,0)$ and $(0,-2q,-b,0)$; a diagonal generator is $(\xi,\xi,0,\xi)$. Orthogonality to these vectors is equivalent to
\begin{equation}\label{eq:horizontal}
2\ip pU=-ar_0^2Z,\qquad 2\ip q{V_2}=-br_0^2Z,\qquad W=-t(U+V_2).
\end{equation}
For the projection $X$ of this horizontal vector to $P$, the base velocity and the metric pairing with the principal circle generator $V$ are
\begin{equation}\label{eq:push}
((U-W)\times p,(V_2-W)\times q),\qquad g_0(X,V)=\ell\theta_t(X)=r_0^2Z.
\end{equation}
The first equality follows from differentiating $g^{-1}q_i$ at $g=1$. For the second, the product circle velocity of length $r_0$ projects to $V$ and its vertical part is perpendicular to the horizontal lift. This identifies the vertical momentum in terms of actual product velocities.

For two horizontal lifts with velocities $(U,V_2,Z,W)$ and $(\widehat U,\widehat V_2,\widehat Z,\widehat W)$ let
\begin{equation}\label{eq:productenergy}
\mathcal P(X,Y)=\tfrac14\left(|U\times\widehat U|^2+|V_2\times\widehat V_2|^2+t^{-1}|W\times\widehat W|^2\right).
\end{equation}
This is the product curvature numerator since each round group of radius two has curvature $1/4$ before scaling. We compute the additional O'Neill term explicitly. For a vertical Killing field $K$ and horizontal local fields $\widetilde X,\widetilde Y$, differentiation of their orthogonality and the Killing equation give
\[
\ip{[\widetilde X,\widetilde Y]}K=-2\ip{\nabla_{\widetilde X}K}{\widetilde Y}.
\]
On a bi-invariant group the connection on left-invariant fields is one half the bracket, and on right-invariant fields it is minus one half the Lie algebra bracket in spatial coordinates (see \cite{KN2,AB}). Thus the derivative of a right multiplication field has the sign $+[X,K]/2$ and that of a left multiplication field has the sign $-[X,K]/2$ in spatial coordinates; the constant circle field makes no contribution. For the vertical vector with group velocities $(-2f_1p+\xi,-2f_2q+\xi,\xi)$ and circle velocity $-af_1-bf_2$, the functional above becomes
\begin{equation}\label{eq:bracketfunctional}
\begin{split}
&-2f_1\ip{p}{U\times\widehat U}-2f_2\ip{q}{V_2\times\widehat V_2}\\
&\qquad-\ip{\xi}{U\times\widehat U+V_2\times\widehat V_2+t^{-1}W\times\widehat W}.
\end{split}
\end{equation}
Let $J_{X,Y}$ be its metric dual in the vertical space, so that it equals the vertical part of the bracket of horizontal local extensions. O'Neill's formula \cite{ONeill} yields
\begin{equation}\label{eq:oneillquotient}
\mathcal E(X,Y):=R_{g_0}(X,Y,Y,X)=\mathcal P(X,Y)+\tfrac34|J_{X,Y}|^2\ge\mathcal P(X,Y),
\end{equation}
where $X,Y$ on the left are projected vectors. In particular $\mathcal P=0$ implies $J_{X,Y}=0$ by \eqref{eq:bracketfunctional}; the two zero sets coincide.

\begin{lemma}\label{lem:zeros}
Assume $ab\ne0$ and $t>0$. A horizontal lift plane has zero curvature precisely when it has a basis with $(U,V_2,Z)=(n,0,0)$ and $(0,n,0)$, where $n$ is a unit vector perpendicular to both $p,q$. For both vectors $W=-tn$.
\end{lemma}
\begin{proof}
If $\mathcal P=0$, the two projections to $U$ and $V_2$ each have rank at most one. The joint projection to $(U,V_2)$ is injective on the horizontal space by \eqref{eq:horizontal}; hence on a two-plane both projections have rank exactly one and distinct kernels. Choose a basis along the kernels. The constraint involving the vanishing component gives $Z=0$ for each vector since $a,b\ne0$. The vanishing cross product of the $W$ components then says that the nonzero $U,V_2$ components are parallel, as $t>0$. Rescaling gives the stated vectors, and the two other constraints give the perpendicularity. Conversely all cross products in \eqref{eq:productenergy} and \eqref{eq:bracketfunctional} vanish for these vectors.
\end{proof}
By \eqref{eq:push}, the projected base vectors are $((1+t)n\times p,tn\times q)$ and $(tn\times p,(1+t)n\times q)$. They span the two longitudinal directions on a product of equators with normal $n$. Thus the remaining zero planes are horizontal for $\theta_t$ and are precisely the longitudinal planes described below. At $p=\pm q$, all unit normals perpendicular to $p$ are allowed. This is the geometric reason for the boundary analysis of the cylinders.

\subsection{Equatorial coordinates and cylinders}\label{subsec:charts}
We use the circle subgroups $I(v)=\exp(iv)$ and $J(v)=\exp(jv)$ of $G$. Set $h=2/\sqrt{1+2t}$ and $R_c=\pi/(2h)$. For $u\in G$ set $N=uju^{-1}$. In a neighborhood of the product of equators with normal $N$ use the local Hopf sections
\begin{equation}\label{eq:chart}
q_i=uJ(s_i)\exp(-kl_i/2),\quad
s_1=x-h\rho/2,\quad s_2=x+h\rho/2,
\end{equation}
with $|l_i|<\pi/2$ and fiber phase $z=e^{i\varphi}$. Conjugating $-i$ gives
\[
p_i=\cos(l_i)(-uJ(s_i)iJ(-s_i)u^{-1})+\sin(l_i)N.
\]
Thus longitude and latitude directions are orthogonal with norms $2|\cos l_i|$ and $1$. These are local coordinates on each sphere (after restricting the periodic variables to small intervals); their transformation to $(x,\rho,l_1,l_2)$ is nonsingular. The two Hopf sections trivialize the associated circle bundle locally, so adjoining a local phase interval gives genuine coordinates on $P$. This remains true at $\rho=0,R_c$: the coordinate Jacobian is a product of the two sphere-coordinate Jacobians and an invertible linear change of longitudes, and does not contain a factor $|p\times q|$. The full periodic parametrization need not be injective.

At $l_1=l_2=0$, for each fixed $u,z$ we use the cylinder map
\begin{equation}\label{eq:cylinder}
c_{u,z}(x,\rho)=[uJ(x-h\rho/2),uJ(x+h\rho/2),z],\quad
x\in\R/(2\pi\Z),\quad 0\le\rho\le R_c.
\end{equation}
The oriented angle from the first equatorial point to the second is $2h\rho$. At $\rho=0$ the two points coincide; at $\rho=R_c$ they are antipodal. The maps are parameterized immersions in the longitudinal directions, not an assertion that the cylinders are globally disjoint or embedded. The ambiguity at the two ends is precisely the nonuniqueness of the equator through $p$ and $\pm p$.

\begin{figure}[ht]
\centering
\begin{tikzpicture}[scale=.90,>=Latex, every node/.style={font=\small}]
\draw[gray] (0,0) circle (1.45);\draw[dashed,gray] (-1.45,0) arc(180:0:1.45 and .55);\draw (-1.45,0) arc(180:360:1.45 and .55);
\draw[->] (0,0)--(0,1.9) node[above]{$N$};
\fill (-1.16,-.33) circle(1.7pt) node[below left]{$p$};\fill (1.05,-.38) circle(1.7pt) node[below right]{$q$};
\draw[->,thick] (-1.1,-.36) arc(225:307:1.45 and .55);
\node[align=center] at (0,-2.0) {A common great circle};
\draw[->] (2.05,0)--(3.0,0);
\draw (3.65,1.05) ellipse(1.12 and .33);\draw (2.53,1.05)--(2.53,-1.05);\draw (4.77,1.05)--(4.77,-1.05);\draw (3.65,-1.05) ellipse(1.12 and .33);\draw[dashed] (3.65,0) ellipse(1.12 and .33);
\node[above] at (3.65,1.43) {$\rho=0:\ \Delta_+$};\node[below] at (3.65,-1.43) {$\rho=R_c:\ \Delta_-$};
\draw[->] (5.0,.8)--(5.0,-.8) node[midway,right]{$\rho$};\draw[->] (3.0,.96) arc(220:300:1.12 and .33);\node at (3.65,.55) {$x$};
\end{tikzpicture}
\caption{The mean longitude and relative angle give the two cylinder coordinates. The two boundary circles project into different embedded spheres in the base.}\label{fig:cylinder}
\end{figure}
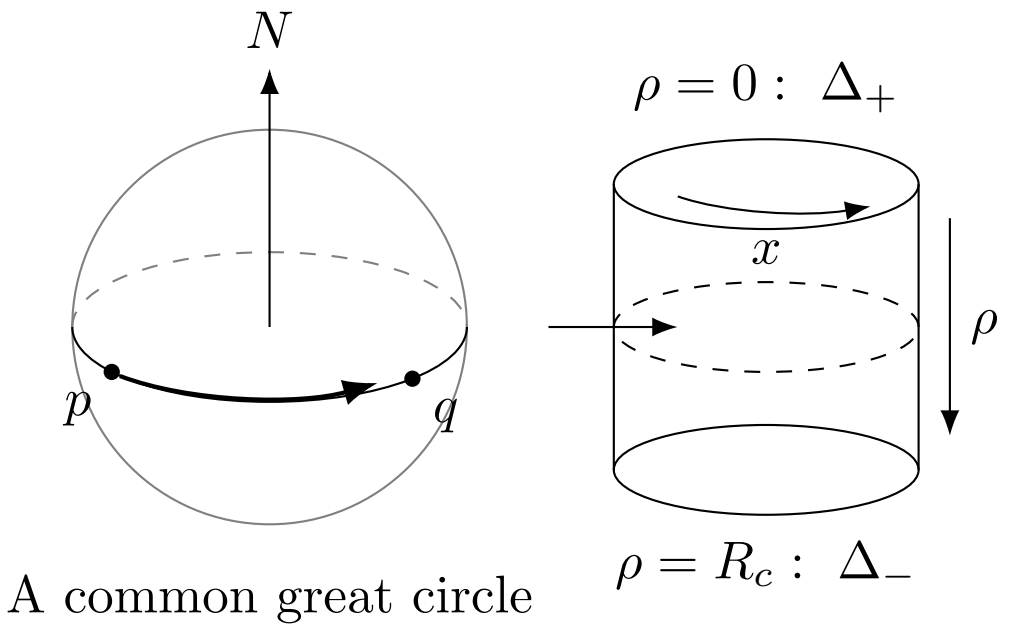

Direct differentiation of \eqref{eq:chart} gives $\theta_0=\dd\varphi-a\sin(l_1)\dd s_1-b\sin(l_2)\dd s_2$. Along the equators the $x,\rho$ coefficients of $\theta_t$ vanish: $A^*$ of a longitudinal tangent vector is parallel to $N$, while $\mu$ and $B_t\mu$ lie in $N^\perp$. In particular $(\dd\theta_t)_{x\rho}=0$ there. Along the equators, $\partial_x=(2N\times p,2N\times q)$ and $\partial_\rho=(-hN\times p,hN\times q)$. Applying $A^*$ gives $4N,0$ respectively. Since $A^*AN=2N$, the longitudinal $b_t$ metric is constant with diagonal entries $8/(1+2t)$ and zero off-diagonal entry. For the second entry use $2h^2=8/(1+2t)$.

The product of equators is totally geodesic for $b_t$. Indeed, simultaneous reflection of the two spheres in $N^\perp$ preserves the product metric and $AA^*$ (cross products transform with the determinant of the orthogonal map); it is an isometry of $b_t$ with this product as a component of its fixed-point set. The fixed-point property implies total geodesicity by uniqueness of geodesics. Since the longitudinal metric coefficients are constant, the lowered Levi--Civita coefficients of $b_t$ with the first two arguments longitudinal and an arbitrary third horizontal argument vanish there. These facts apply also at coincident and antipodal equatorial points. We have therefore identified a flat longitudinal metric and genuine local coordinates even at both end strata. In the next section we derive the curvature variation that the tensors on these cylinders must satisfy.

%% file: sections/04-variation.tex
\section{The curvature variation and the required tensor identities}\label{sec:variation}
Classical curvature-increasing metric variations were studied in \cite{Ehrlich1,Ehrlich2,Strake}; for positivity questions for connection metrics see \cite{CDR,STT}. The zero-plane description reduces the first part of the deformation problem to a calculation on the cylinders \eqref{eq:cylinder}. However, the curvature of an ambient metric cannot be computed merely from the restriction of that metric to a surface. We therefore first compute in the full five-dimensional bundle coordinates of Section~\ref{subsec:charts}. The calculation identifies the terms that must be prescribed on the cylinders and the terms that will need control away from them.

Let $H,Q$ be smooth symmetric covariant two-tensors on $P$ that vanish when either argument is vertical for $\pi$. They may depend on the fiber coordinate. For fixed $t,\varepsilon$ let
\begin{equation}\label{eq:deform}
g_s=g_0+sH+s^2\varepsilon^{-2}Q.
\end{equation}
On the compact manifold $P$ this is positive definite for sufficiently small $|s|$, since positive definiteness is an open condition and $g_0$ is positive definite. The plane itself is kept fixed when the curvature is differentiated in $s$. We work with its numerator rather than the changing area denominator.

\subsection{The curvature formula in a horizontal frame}\label{subsec:frame}
Write $y=(x,\rho,l_1,l_2)$ and $\theta_t=\dd\varphi+\sum_i\theta_i\dd y_i$. Put
\[
e_0=\partial_\varphi,\quad e_i=\partial_{y_i}-\theta_i\partial_\varphi\ (1\le i\le4),\quad D_i f=e_i(f).
\]
The coefficients $\theta_i$ are independent of $\varphi$. With $\Omega_{ij}=\partial_i\theta_j-\partial_j\theta_i$, the only possibly nonzero frame brackets are $[e_i,e_j]=-\Omega_{ij}e_0$. Here $\Omega_{ij}$ is the curvature of $\theta_t$, not that of the initial connection $\theta_0$. The metric has a horizontal block $B(s)=B(0)+sH+s^2\varepsilon^{-2}Q$ and a vertical entry $\ell$; the displayed tensors in the block denote their frame coefficients. The mixed entries vanish for all $s$.

Put $C_{ijk}=g_s(\nabla_{e_i}e_j,e_k)$ and use a dot for $\partial_\varphi$. The Koszul formula (see \cite[Vol.~I, Ch.~IV]{KN1}) gives, for horizontal indices $i,j,k$,
\begin{align}
 C_{ijk}&=\tfrac12(D_iB_{jk}+D_jB_{ik}-D_kB_{ij}),\label{eq:C1}\\
 C_{ij0}&=-\tfrac12(\dot B_{ij}+\ell\Omega_{ij}),\quad
 C_{i0j}=C_{0ij}=\tfrac12(\dot B_{ij}+\ell\Omega_{ij}),\label{eq:C2}\\
 C_{i00}&=C_{0i0}=\tfrac12\partial_i\ell,\quad C_{00i}=-\tfrac12\partial_i\ell,\quad C_{000}=0.\label{eq:C3}
\end{align}
For example the only nonzero bracket term in $2C_{ij0}$ is $g_s([e_i,e_j],e_0)=-\ell\Omega_{ij}$ and the only derivative term is $-D_0B_{ij}$. Metric compatibility and torsion-freeness give the other mixed coefficients. In \eqref{eq:C3} we use $D_0\ell=0$.

Let $g^{mn}$ denote the inverse full metric and $c^m_{ij}$ the bracket coefficients. Our convention $R_{ijkl}=g_s(R(e_i,e_j)e_k,e_l)$ gives
\begin{equation}\label{eq:Rfull}
\begin{split}
R_{ijkl}={}&D_i C_{jkl}-D_j C_{ikl}\\
&+\sum_{m,n}g^{mn}(C_{ikm}C_{jln}-C_{jkm}C_{iln})
-\sum_m c^m_{ij}C_{mkl}.
\end{split}
\end{equation}
Indeed metric compatibility gives $g_s(\nabla_{e_i}\nabla_{e_j}e_k,e_l)=D_i C_{jkl}-g_s(\nabla_{e_j}e_k,\nabla_{e_i}e_l)$; subtract the expression with $i,j$ exchanged and the term from $[e_i,e_j]$. In particular the products in \eqref{eq:Rfull} involve the inverse vertical entry $\ell^{-1}$. Throughout, the numerator for a pair of tangent vectors with frame components $v^i,w^j$ is the contraction $\sum_{i,j,k,l}R_{ijkl}v^iw^jw^kv^l$. For independent vectors its sign is the sign of sectional curvature, since the denominator is $g_s(v,v)g_s(w,w)-g_s(v,w)^2>0$. This computation uses the actual Levi--Civita connection of the smooth metric in the local frame, not the curvature of an induced metric on a cylinder.

\subsection{Vanishing first variation on the equatorial planes}\label{subsec:exact}
Take $i=1,2$ to refer to $x,\rho$. At an equatorial point $l_1=l_2=0$ we have $\theta_1=\theta_2=\Omega_{12}=0$. All $C_{ijm}$ with $i,j\in\{1,2\}$ vanish at $s=0$, for horizontal $m$ by total geodesicity and constant longitudinal coefficients, and for $m=0$ by \eqref{eq:C2}. Longitudinal derivatives of $\theta_1,\theta_2$ vanish there as well.

For a tensor on a flat surface the Codazzi equation is $(\nabla_X H)(Y,Z)=(\nabla_Y H)(X,Z)$; see \cite{Besse,Strake} for the general tensor terminology and curvature variations. On a cylinder with constant metric in the two coordinates it is precisely
\begin{equation}\label{eq:codazzi}
\partial_\rho H_{11}=\partial_x H_{12},\qquad
\partial_\rho H_{12}=\partial_x H_{22}.
\end{equation}
We require this condition only for the two longitudinal components, with all other chart parameters fixed, not for the full ambient tensor. Define the linear operator on symmetric two-by-two fields by
\begin{equation}\label{eq:L}
\Lop(F)=-\tfrac12(\partial_\rho^2F_{11}+\partial_x^2F_{22}-2\partial_x\partial_\rho F_{12}).
\end{equation}
Equation \eqref{eq:codazzi} implies $\Lop(H)=0$ by differentiating each equation once. If \eqref{eq:codazzi} holds at every phase, $\dot H$ satisfies it too. We will use the latter fact in the transverse estimate.

\begin{lemma}\label{lem:exact}
Suppose the longitudinal components of $H$ satisfy \eqref{eq:codazzi} along the cylinders. Then at each equatorial point
\begin{equation}\label{eq:exactR}
R_{1221}(g_s)=s^2\left\{\varepsilon^{-2}\Lop(Q)+\mathcal J(s)-\frac{\det(\dot H+s\varepsilon^{-2}\dot Q)}{4\ell}\right\},
\end{equation}
where the determinant uses just the two longitudinal indices and
\begin{align*}
F(s)&=H+s\varepsilon^{-2}Q,\qquad
 C^F_{ijm}=\tfrac12(D_iF_{jm}+D_jF_{im}-D_mF_{ij}),\\
\mathcal J(s)&=\sum_{m,n=1}^4(B(s)^{-1})_{mn}
(C^{F(s)}_{12m}C^{F(s)}_{21n}-C^{F(s)}_{22m}C^{F(s)}_{11n}).
\end{align*}
In particular the first derivative in $s$ vanishes there.
\end{lemma}
\begin{proof}
In \eqref{eq:Rfull} with indices $1,2,2,1$, the derivative terms reduce at the equator to $\Lop(B(s))$ because the longitudinal $D_i$ are ordinary derivatives there. The longitudinal metric block of $B(0)$ is constant, and $\Lop(H)=0$, leaving $s^2\varepsilon^{-2}\Lop(Q)$. All background coefficients $C_{ijm}$ for the longitudinal pair vanish, so the horizontal products give precisely $s^2\mathcal J(s)$. By \eqref{eq:C2}, the vertical product $(C_{120}C_{210}-C_{220}C_{110})/\ell$ is $-s^2\det(\dot H+s\varepsilon^{-2}\dot Q)/(4\ell)$. The bracket term is zero since $\Omega_{12}=0$. These are all the terms of \eqref{eq:Rfull}.
\end{proof}

Using $\ell^{-1}=\varepsilon^{-2}+\beta_t$, the coefficient of $s^2$ in \eqref{eq:exactR} is
\begin{equation}\label{eq:coefficient}
\varepsilon^{-2}\left(\Lop(Q)-\tfrac14\det\dot H\right)+\mathcal J(0)-\tfrac14\beta_t\det\dot H.
\end{equation}
The last two terms are independent of $\varepsilon$ provided $H,Q$ are. Thus the two tasks for the construction are the Codazzi condition \eqref{eq:codazzi} and a positive lower bound for the expression in parentheses in \eqref{eq:coefficient}. We first solve them on the cylinders. The ambient extension is needed before applying \eqref{eq:exactR}, since $\mathcal J(0)$ also involves transverse derivatives. Section~\ref{sec:positivity} then controls the first variation for planes near the original zero planes. This final step is indispensable: for instance the scalar function $d^2-2sd+cs^2$ has positive value at $d=0$ when $c>0$, but a negative minimum when $0<c<1$ and $s\ne0$.

%% file: sections/05-harmonics.tex
\section{Compatibility of the boundary data and polynomial lifts}\label{sec:harmonics}
The tensors in Section~\ref{sec:variation} should depend on the fiber phase: their phase derivative occurs in \eqref{eq:coefficient}. To define such coefficients near the two ends of a cylinder, we must account for the transition functions of the restricted bundles. We now construct smooth phase functions at both ends whose angular averages coincide and whose averaged phase derivatives do not vanish simultaneously. These are precisely the inputs of the Codazzi interpolation in Section~\ref{sec:cylinder}.

Let $\Delta_+=\{(p,p):p\in S^2\}$ and $\Delta_-=\{(p,-p):p\in S^2\}$. The inclusions identify the first sphere with each of these submanifolds. Pulling back $x,y$ gives $(u,u)$ on the first and $(u,-u)$ on the second, where $u$ is the positive generator of $H^2(S^2;\Z)$, because the antipodal map of $S^2$ has degree $-1$. Thus the restricted Chern numbers are $c_0=a+b$ and $c_1=a-b$.

At the ends of \eqref{eq:cylinder}, the respective pairs of Hopf lifts are
\[(q_c,q_c),\qquad(q_c,q_cJ(\pi/2)).\] For the first take $q_c=uJ(x)$; for the second take $q_c=uJ(x-\pi/4)$. As $I(\alpha)J(\pi/2)=J(\pi/2)I(-\alpha)$, the change $q_c\mapsto q_c I(\alpha)$ must be accompanied by $z\mapsto z\exp(-ic_\sigma\alpha)$ for $\sigma=0,1$. Hence a phase function $z^d U(q_c)$ is well defined on the corresponding restricted bundle if $U(q_c I(\alpha))=\exp(idc_\sigma\alpha)U(q_c)$. This is the equivariance condition we will impose.

\begin{remark}[A characteristic-class restriction]\label{rem:obstruction}
For comparison, a single nonvanishing complex tensor component of a specified weight can have a topological obstruction. On an oriented surface $\Sigma$ let $K_\Sigma$ denote its canonical complex line of $(1,0)$ covectors. For a sphere, $c_1(K_\Sigma^{\otimes2})=-4$ in the positive generator. Trace-free symmetric covariant two-tensors have two conjugate weight components upon complexification, corresponding to $K_\Sigma^{\otimes2}$ and its conjugate. With the convention that a Fourier weight $m$ corresponds to an associated line $E_m$ with first Chern class $m c_1(P|_\Sigma)$, a nowhere-zero section of $E_m\otimes K_\Sigma^{\otimes2}$ would require $m(a\pm b)=4$ when $\Sigma=\Delta_\pm$; for the conjugate tensor component the condition is $m(a\pm b)=-4$. Indeed a nowhere-zero section trivializes its line bundle and first Chern classes add under tensor product \cite{MS}. This is only an obstruction to a prescribed nonvanishing component. It does not rule out general one-mode perturbations or establish a spectral obstruction. Our construction below does not require either component to be everywhere nonzero and does not invoke this restriction as a hypothesis.
\end{remark}

Identify $G$ with the unit quaternions and use $N(u)=uju^{-1}$, $\nu(u)=\ip{N(u)}j$. All circle averages in this section are divided by $2\pi$. The angular average along $uJ(x)$ is distinct from the phase variable $z$ in the bundle fiber.

\begin{lemma}[Removing low polynomial moments]\label{lem:momentspoly}
For any nonnegative integer $n$ and $\delta>0$ there exist even complex polynomials $p_4,p_8$ in one real variable, both orthogonal to polynomials of degree less than $2n$ in $L^2([-1,1])$, and an arbitrarily large $L>0$ such that
\[
\sup_{|v|\le1}|p_4(v)-e^{iLv^2}|<\delta,\qquad
\sup_{|v|\le1}|p_8(v)-e^{2iLv^2}|<\delta.
\]
\end{lemma}
\begin{proof}
The even moments of $e^{iLv^2}$ on $[0,1]$ can be written as
\[\int_0^1 v^{2h}e^{iLv^2}\dd v=\frac12\int_0^1 w^{h-1/2}e^{iLw}\,\dd w.\] They tend to zero by the Riemann--Lebesgue lemma, or by approximating the integrable weight by step functions and integrating the exponentials. The same holds for $2L$. Let $M_{hj}=1/(2h+2j+1)$ for $0\le h,j<n$. For real $v\ne0$,
\[
v^TMv=\int_0^1\left(\sum_{j=0}^{n-1}v_jx^{2j}\right)^2\dd x>0,
\]
so $M$ is invertible. Define $\Pi f=\sum c_j x^{2j}$ on even continuous functions by taking $Mc$ equal to the first $n$ even moments on $[0,1]$. This is a bounded linear operator for the supremum norm, and $\Pi e^{iLv^2},\Pi e^{2iLv^2}$ tend uniformly to zero. Choose $L$ so that these norms are less than $\delta/2$. By polynomial approximation of continuous functions on $[0,1]$ in the variable $v^2$, choose even polynomials $q_4,q_8$ approximating the respective exponentials within $\delta/(2(1+\|\Pi\|))$. Then $p_d=q_d-\Pi q_d$ have the desired errors and moments. Odd moments vanish by parity. For $n=0$, take $\Pi=0$.
\end{proof}

\begin{lemma}[Lifting a prescribed angular average]\label{lem:lift}
Let $m\in2\Z$. For every even polynomial $p$ on $[-1,1]$ orthogonal to polynomials of degree less than $|m|$, there exists a polynomial function $U:G\to\C$ in the real quaternion coordinates satisfying
\begin{align}
U(uI(v))&=e^{2imv}U(u),\label{eq:liftweight}\\
\frac1{2\pi}\int_0^{2\pi}U(uJ(v))\,\dd v&=p(\nu(u)).\label{eq:liftmean}
\end{align}
\end{lemma}
\begin{proof}
We use the usual Legendre and spherical harmonic bases (see \cite[Ch.~2]{AH}). Expand $p$ in Legendre polynomials $P_l$; only even degrees $l\ge|m|$ occur. Let $\mathcal H_l$ be the complex space of restrictions to the unit sphere of homogeneous harmonic polynomials of degree $l$. Rotations act by $(R\cdot Y)(v)=Y(R^{-1}v)$. Choose the harmonic $Y$ of azimuthal weight $-m$ around the $i$-axis: in polar coordinates about $i$ one may take, with the appropriate azimuth convention,
\[
Y(\vartheta,\phi)=(\sin\vartheta)^{|m|}P_l^{(|m|)}(\cos\vartheta)e^{-im\phi}.
\]
Here $P_l^{(|m|)}$ is the ordinary derivative. The Legendre equation gives its spherical Laplace eigenvalue $-l(l+1)$ and the expression is the restriction of a homogeneous harmonic polynomial. In particular $Y(j)\ne0$: the coefficient of $v^{|m|}$ in $P_l(v)$ is nonzero by Rodrigues' formula when $l-|m|$ is even and nonnegative. Rotation about $i$ through angle $\alpha$ acts on $Y$ by multiplication by $e^{im\alpha}$.

Averaging $Y$ over rotations about $j$ projects it to the axisymmetric subspace of $\mathcal H_l$. This subspace is one-dimensional (the Legendre equation and regularity at the poles), so the average equals $Y(j)P_l(\ip{\,\cdot\,}j)$ by evaluating at $j$. For $R_u(v)=uvu^{-1}$ put $U_l(u)=(R_u\cdot Y)(j)/Y(j)$. Since $R_{I(v)}$ rotates through $2v$, this gives \eqref{eq:liftweight}. Averaging $R_{uJ(v)}\cdot Y$ first averages $Y$ about $j$, giving $P_l(\ip{j}{R_uj})$. The inverse rotation has polynomial entries on unit quaternions, so $U_l$ is polynomial. The linear combination with the Legendre coefficients of $p$ proves the assertion.
\end{proof}

\begin{theorem}[Four compatible polynomial lifts]\label{thm:lifts}
For integers $c_0,c_1$ there exist even complex polynomials $p_4,p_8$ and polynomial functions $U_{\sigma,d}:G\to\C$, $\sigma\in\{0,1\}$, $d\in\{4,8\}$, with
\begin{align*}
U_{\sigma,d}(uI(v))&=e^{idc_\sigma v}U_{\sigma,d}(u),\\
\frac1{2\pi}\int_0^{2\pi}U_{\sigma,d}(uJ(v))\,\dd v&=p_d(\nu(u)),
\end{align*}
and, uniformly for $v\in[-1,1]$ and $|z|=1$,
\begin{equation}\label{eq:twoavg}
(\Ree(z^4p_4(v)))^2+(\Ree(z^8p_8(v)))^2\ge3/16.
\end{equation}
\end{theorem}
\begin{proof}
Choose $n\ge4\max(|c_0|,|c_1|)$ and use Lemma~\ref{lem:momentspoly} with $\delta=1/8$. Apply Lemma~\ref{lem:lift} with the even integer $m=dc_\sigma/2$; then $|m|\le2n$. To prove \eqref{eq:twoavg}, set $u_0=\Ree(z^4e^{iLv^2})$. The corresponding real part for the second exponential is $2u_0^2-1$. Their squared sum is
\[
u_0^2+(2u_0^2-1)^2=4(u_0^2-3/8)^2+7/16\ge7/16.
\]
Each real error has magnitude at most $1/8$. By $(x+y)^2\ge x^2/2-y^2$ the squared sum of the approximating parts is at least $7/32-2/64=3/16$.
\end{proof}
The degrees of the polynomials may depend on the Chern coefficients, but the lower bound in \eqref{eq:twoavg} does not. No nonvanishing assertion is made for either lift individually: it is the pair of averaged phase derivatives that is bounded away from zero. The lifting argument is needed to enforce equivariance at the two ends while retaining common averages; it is not merely an approximation of arbitrary functions on the cylinder.

\subsection{The boundary primitives and their phase derivatives}\label{subsec:primitives}
Take $c_0=a+b,c_1=a-b$ in Theorem~\ref{thm:lifts}. Define
\[
F_{\sigma,d}(u,z)=\tfrac1d\Imm(z^d U_{\sigma,d}(u)),\qquad
f_{\sigma,d}(u,z)=\Ree(z^d U_{\sigma,d}(u)).
\]
The factor $1/d$ makes $\partial_\varphi F_{\sigma,d}=f_{\sigma,d}$ when $z=e^{i\varphi}$. By the equivariance computed at the beginning of the section, the functions descend on the restricted bundles. For a fixed cylinder parameter $(u,z)$, the boundary functions for the first weight are $F_{0,4}(uJ(x),z)$ and $F_{1,4}(uJ(x-\pi/4),z)$; use the corresponding pair with weight $8$ for the second. Their averages agree, since $N(uJ(-\pi/4))=N(u)$, and the same is true of their phase derivatives. The squared sum of the two common means of the derivatives is bounded below by $3/16$. This is the input needed for Section~\ref{sec:cylinder}: we will interpolate the primitives to obtain $H$ and use their derivatives to control $-\det\dot H/4$.

%% file: sections/06-cylinder.tex
\section{Construction on the cylinders}\label{sec:cylinder}
We now solve the two-dimensional problem identified in Section~\ref{sec:variation}. We first interpolate the compatible boundary primitives by a Codazzi tensor. The determinant of its phase derivative does not in general have a positive pointwise lower bound. We will instead control two radial integrals and then use the second tensor $Q$ to obtain pointwise positivity without changing the boundary data. Keeping these two parts separate is important: $H$ satisfies a first-order differential constraint, whereas $Q$ is used to change the second variation.

Let $C=(\R/P_0\Z)\times[0,R_c]$, with $P_0,R_c>0$ (for the geometric application $P_0=2\pi$ and $R_c$ is as in Section~\ref{subsec:charts}). Use $\av v=P_0^{-1}\int_0^{P_0}v(x)\dd x$ for the angular mean. For a smooth mean-zero periodic function $v$, let $J_0v$ be its unique mean-zero periodic primitive; explicitly, subtract the mean from $x\mapsto\int_0^xv(y)\dd y$. The operator commutes with angular translations and differentiation in external smooth parameters. Set $J_0^2=J_0\circ J_0$.

\begin{proposition}[Codazzi interpolation]\label{prop:interpolation}
Let $f_0,f_1,g_0,g_1$ be smooth $P_0$-periodic functions, with $\av{f_i}=F$, $\av{g_i}=G$. Let $C_0$ be a smooth function of $\rho$ equal to $-F$ near both ends. There exists a smooth periodic symmetric Codazzi tensor $S$ with coefficients on sufficiently small end collars of the form
\begin{equation}\label{eq:collar}
\begin{split}
S_{11}&=f_i+(\rho-e_i)g_i'-\tfrac12(\rho-e_i)^2f_i'',\\
S_{12}&=g_i-(\rho-e_i)f_i',\qquad S_{22}=-f_i,
\end{split}
\end{equation}
where $e_0=0,e_1=R_c$ and primes denote angular derivatives. The construction is linear in the data (including $C_0$), commutes with angular translations, and depends smoothly on smooth external parameters.
\end{proposition}
\begin{proof}
Choose smooth radial cutoffs $\chi_0,\chi_1$, equal to one for $\rho\le R_c/6$ and $\rho\ge5R_c/6$, respectively, vanishing for $\rho\ge R_c/3$ and $\rho\le2R_c/3$, respectively. Take values in $[0,1]$. Define the potential
\begin{equation}\label{eq:potential}
\begin{split}
u(x,\rho)=\sum_{i=0}^1\chi_i(\rho)\big[&J_0^2(f_i-F)(x)+(\rho-e_i)J_0(g_i-G)(x)\\
&-\tfrac12(\rho-e_i)^2(f_i(x)-F)\big].
\end{split}
\end{equation}
Set $S=\left(\begin{smallmatrix}F&G\\G&C_0(\rho)\end{smallmatrix}\right)+\operatorname{Hess}u$ in the flat coordinate frame. The radial background satisfies \eqref{eq:codazzi}, and the Hessian does so by commutation of derivatives. On either constant collar, differentiation of \eqref{eq:potential} gives exactly \eqref{eq:collar}. All operations commute with translation because $J_0$ is uniquely normalized. Differentiating the finite integrals defining the means and primitives gives smooth parameter dependence. Thus when the input functions and $C_0$ are phase derivatives of corresponding primitives, the resulting tensor is the phase derivative of the interpolation of the primitives.
\end{proof}
The cutoff in \eqref{eq:potential} multiplies the potential, not its Hessian: the latter operation would generally violate the Codazzi equations. This is also why the interpolation can be localized to the ends without losing the differential constraint. Extending its restriction to an ambient tensor is a separate problem addressed in Section~\ref{sec:realization}.

\subsection{The angular mean of the determinant}\label{subsec:moments}
For the tensor of Proposition~\ref{prop:interpolation} write $E(\rho)=\int_0^{P_0}u_x(x,\rho)^2\dd x$. The following identity retains all the terms arising from derivatives of the cutoffs.
\begin{lemma}\label{lem:detidentity}
\begin{equation}\label{eq:detidentity}
-\av{\det S}=G^2-FC_0(\rho)+\frac{E''(\rho)}{2P_0}.
\end{equation}
\end{lemma}
\begin{proof}
The linear terms in the determinant expansion have zero integral, since $u$ has zero mean at each radius. The quadratic terms are $u_{xx}u_{\rho\rho}-u_{x\rho}^2$. By periodic integration by parts,
\[
\int_0^{P_0}u_{xx}u_{\rho\rho}\dd x=-\int_0^{P_0}u_xu_{x\rho\rho}\dd x,
\quad E''=2\int_0^{P_0}(u_{x\rho}^2+u_xu_{x\rho\rho})\dd x.
\]
Substitution gives \eqref{eq:detidentity}.
\end{proof}

For an integrable function $v$ on $[0,R_c]$ put
\[
M_+(v)=\int_0^{R_c}\rho v(\rho)\dd\rho,\qquad
M_-(v)=\int_0^{R_c}(R_c-\rho)v(\rho)\dd\rho.
\]
These two moments characterize the obstruction to solving a radial equation $B''=v$ with $B,B'$ zero near both ends, provided $v$ itself vanishes there. Indeed, integrating twice with zero initial data gives the two endpoint conditions $\int v=0$ and $\int (R_c-\rho)v=0$, equivalent to $M_+=M_-=0$. This explains the choice of affine weights. We shall arrange positivity of both moments of the angular mean, leaving enough freedom to redistribute the determinant term by a second derivative.

Let $\chi=((1-\chi_0)(1-\chi_1))^2$. It vanishes on the end collars and is identically one in the middle third. Replace $g_i$ by $Tg_i$ for $T\ge1$ and take $C_0=-F-\lambda\chi F$, $\lambda>0$. Denote the tensor and potential by $S_T,u_T$ and put $A_T=-\det S_T/4$. Set
\[
E_i=\int_0^{P_0}[J_0(f_i-F)]^2\dd x,\qquad
B_i=\int_0^{P_0}J_0(f_i-F)(g_i-G)\dd x.
\]
The endpoint values of $E_T=\int u_{T,x}^2$ and $E_T'$ are $E_i$ and $2TB_i$, respectively, because $u_{T,x}=J_0(f_i-F)$ and $u_{T,x\rho}=T(g_i-G)$ at the corresponding end. Integrating \eqref{eq:detidentity} with the two affine weights gives
\begin{align}
M_+(\av{A_T})&=\frac{R_c^2}{8}(F^2+T^2G^2)+\frac{\lambda F^2}{4}M_+(\chi)
+\frac{2R_c TB_1-E_1+E_0}{8P_0},\label{eq:mplus}\\
M_-(\av{A_T})&=\frac{R_c^2}{8}(F^2+T^2G^2)+\frac{\lambda F^2}{4}M_-(\chi)
+\frac{-2R_c TB_0+E_1-E_0}{8P_0}.\label{eq:mminus}
\end{align}
For example $\int\rho E_T''=R_c E_T'(R_c)-E_T(R_c)+E_T(0)$; the other identity is analogous. No pointwise sign of $A_T$ is required.

\begin{proposition}[Positive moments uniformly in the parameters]\label{prop:momentproduction}
Suppose the cylinder data depend smoothly on a parameter in a compact set $K$ and $F^2+G^2\ge\delta_0>0$ there. For any $j_0>0$ there are common choices $T\ge1,\lambda>0$ for which both moments \eqref{eq:mplus}--\eqref{eq:mminus} are at least $j_0$ for every parameter.
\end{proposition}
\begin{proof}
The absolute values of the endpoint error expressions are at most $b_0T+c_0$ for common nonnegative constants $b_0,c_0$ by compactness. Put $m_0=\min(M_+(\chi),M_-(\chi))>0$ and choose $\lambda=R_c^2T^2/(2m_0)$. Both lower bounds are then at least $R_c^2\delta_0T^2/8-b_0T-c_0$, which exceeds $j_0$ for sufficiently large $T$. The choice is uniform on $K$.
\end{proof}

\subsection{A correction near both ends}\label{subsec:repair}
At either end the determinant term is $(f_i^2+T^2g_i^2)/4\ge0$, but the functions may both vanish at a point. Before redistributing the interior term we need strict positivity at the ends. We now construct a correction which is smooth on the ambient base and has zero moments, so it leaves the preceding estimates unchanged. The polynomial in the next lemma is chosen so that the second radial derivative has a prescribed form and the coefficient depends polynomially on $1-\ip p q^2$ when realized on $B$.

For $\kappa>0$ and $w=\pi/R_c$ put
\begin{equation}\label{eq:basicpoly}
\begin{split}
P_6(z)&=z+\tfrac13 z^2+\tfrac{8}{45}z^3+\tfrac4{35}z^4+\tfrac{128}{1575}z^5+\tfrac{128}{2079}z^6,\\
B_*(\rho)&=-\frac{\kappa}{w^2}P_6(\sin^2(w\rho)),\qquad
D(\rho)=\kappa\big(1-\tfrac{1024}{231}\sin^{12}(w\rho)\big).
\end{split}
\end{equation}
\begin{lemma}\label{lem:repair}
One has $-B_*''/2=D$, $B_*(0)=B_*(R_c)=B_*'(0)=B_*'(R_c)=0$. Consequently $M_+(D)=M_-(D)=0$, whereas $D(0)=D(R_c)=\kappa$.
\end{lemma}
\begin{proof}
Comparing coefficients gives $(1-2z)P_6'(z)+2z(1-z)P_6''(z)=1-(1024/231)z^6$. In fact if the coefficient of $z^j$ is $c_j$, the condition is $c_1=1$ and $c_{j+1}=2j^2c_j/((j+1)(2j+1))$ for $1\le j\le5$. For $z=\sin^2(w\rho)$, $(z')^2=4w^2z(1-z)$ and $z''=2w^2(1-2z)$, yielding the differential identity by the chain rule. The endpoint equalities follow from $z=z'=0$ there. Integrating by parts against each affine weight proves the moment equalities.
\end{proof}

\subsection{Redistribution in the interior}\label{subsec:redistribution}
The remaining problem is independent of the bundle geometry. Given a function with positive endpoint values and positive moments of its angular average, we want to add the longitudinal curvature operator of a tensor supported away from the boundary to make the result everywhere positive. The two moment conditions permit a positive target with the same affine moments. The difference between the target and the original function can then be separated into its angular mean, to be inverted radially, and its mean-zero angular part, to be inverted periodically.

\begin{theorem}[Positive redistribution relative to the boundary]\label{thm:redistribution}
Let $K$ be a compact parameter space contained in a Euclidean space and let $A(p,x,\rho)$ be smooth in a neighborhood of $K\times C$, periodic in $x$. Suppose for some $j_0,\kappa>0$ and every $p\in K$,
\begin{equation}\label{eq:momenthyp}
M_\pm(\av A)\ge j_0,\qquad A(p,x,0),A(p,x,R_c)\ge\kappa.
\end{equation}
There exist $d,\gamma>0$ and a smooth periodic diagonal tensor $Q_C$ depending smoothly on the parameters, identically zero for $\rho\le d$ and $\rho\ge R_c-d$, such that
\begin{equation}\label{eq:redistribution}
A-\tfrac12\partial_\rho^2(Q_C)_{11}-\tfrac12\partial_x^2(Q_C)_{22}\ge\gamma.
\end{equation}
The construction commutes with translations in $x$.
\end{theorem}
\begin{proof}
By compactness choose $M\ge1$ bounding $|A|$ and a common collar width $c>0$ on which $A\ge\kappa/2$. Let $\chi_d$ be a smooth radial cutoff valued in $[0,1]$, equal to one on the end collars of width $d$ and supported in those of width $2d<c$. Choose $0<\gamma<\kappa/2$ with $\gamma R_c^2/2<j_0/4$. The function $B_0=\chi_d A+(1-\chi_d)\gamma$ agrees with $A$ near the ends and is at least $\gamma$. The contributions of the collars to either moment are bounded by $4dR_c(M+\gamma)$. For sufficiently small common $d$, both moments of $\av{B_0}$ are less than $j_0/2$. Thus the remaining moments $m_\pm=M_\pm(\av{A-B_0})$ satisfy $0<m_{\min}\le m_\pm\le m_{\max}$ for common constants, with $m_{\min}=j_0/2$.

Choose $0<\zeta<R_c/4$ with $\zeta/(R_c-\zeta)<m_{\min}/m_{\max}$. Choose nonnegative smooth functions $\psi_-$ and $\psi_+$ of integral one supported in $(\zeta/2,\zeta)$ and $(R_c-\zeta,R_c-\zeta/2)$ respectively. Decrease $d$ if necessary to have $2d<\zeta/2$; the same moment bounds can be used after decreasing $d$. In the order $(+,-)$ the moment columns of $\psi_+,\psi_-$ have the form $(a_0,c_1)^T,(b_1,d_1)^T$ with $a_0,d_1\ge R_c-\zeta$ and $0<b_1,c_1\le\zeta$. Their determinant $a_0d_1-b_1c_1$ is positive. Hence the unique solution of the two moment equations is
\[
u=\frac{d_1m_+-b_1m_-}{a_0d_1-b_1c_1},\qquad
v=\frac{a_0m_--c_1m_+}{a_0d_1-b_1c_1}.
\]
Both coefficients are positive by the choice of $\zeta$. Put $B_{\mathrm{pos}}=B_0+u\psi_++v\psi_-$ and $W=B_{\mathrm{pos}}-A$. Then $B_{\mathrm{pos}}\ge\gamma$, $W$ vanishes near the ends, and $M_\pm(\av W)=0$. Adding the moments also gives $\int_0^{R_c}\av W=0$. Define
\begin{align}
(Q_C)_{11}(\rho)&=-2\int_0^\rho(\rho-r)\av{W(\cdot,r)}\dd r,\label{eq:Q11}\\
(Q_C)_{22}(x,\rho)&=-2J_0^2(W(\cdot,\rho)-\av{W(\cdot,\rho)})(x),\quad (Q_C)_{12}=0.\label{eq:Q22}
\end{align}
By the fundamental theorem of calculus and the defining property of $J_0$, the left side of \eqref{eq:redistribution} equals $A+W=B_{\mathrm{pos}}$. The second diagonal entry vanishes on the end collars because $W$ does. The first vanishes on the left by its definition, and on the right because both $\int\av W$ and $\int r\av W$ are zero. These statements hold on neighborhoods rather than merely to some finite order at the endpoints. All operations are smooth in the parameters and commute with angular translations, since the functions used in the linear moment system are radial and $J_0$ is uniquely normalized.
\end{proof}

\begin{corollary}\label{cor:cylinder}
For the four lifts of Theorem~\ref{thm:lifts}, there are common $T,\lambda,d,\gamma>0$ and a smoothly varying family of tensors $S,Q_C$ on the cylinders \eqref{eq:cylinder} such that both $S$ and its phase derivative satisfy the Codazzi equations and
\begin{equation}\label{eq:cylgain}
-\tfrac14\det(\partial_\varphi S)+D-\tfrac12\partial_\rho^2(Q_C)_{11}-\tfrac12\partial_x^2(Q_C)_{22}\ge\gamma.
\end{equation}
Moreover $Q_C=0$ on common end collars.
\end{corollary}
\begin{proof}
The parameter space $G\times S^1$ is compact. In Proposition~\ref{prop:interpolation} use the pairs of primitives with weights $4,8$ as $f_i,g_i$, respectively, as specified in Section~\ref{subsec:primitives}. Their vertical derivatives have equal means at both ends, whose squared sum is at least $3/16$. Apply Proposition~\ref{prop:momentproduction} to these derivatives and choose the same $T,\lambda$ for the primitives themselves, with $C_0=-F-\lambda\chi F$. Linearity gives the determinant gain for the vertical derivative of the interpolated tensor. By Lemma~\ref{lem:repair}, adding $D$ preserves both moments and gives endpoint values at least $\kappa$. Apply Theorem~\ref{thm:redistribution} to $A=-\det(\partial_\varphi S)/4+D$.
\end{proof}
Uniformity here is for fixed $a,b,t$ over the compact family of cylinders. In particular it does not assert a uniform bound on the tensors as the Chern class varies. All choices so far are independent of $\varepsilon,r_0$. We now show that these two-dimensional coefficients are restrictions of genuine smooth tensors on the total space.

%% file: sections/07-realization.tex
\section{Smooth realization on the total space}\label{sec:realization}
Corollary~\ref{cor:cylinder} provides coefficients only in the two longitudinal directions for each cylinder. A priori these coefficients need not be the restrictions of a smooth tensor on $P$: distinct cylinders meet over the two spheres $\Delta_\pm$, and the normal determining the equator is not defined there. We therefore construct tensors on the regular part of the base and give separate formulas near the two spheres. Throughout this section fix $ab\ne0$ and $t>0$, with $R_c,P_0$ as in Section~\ref{subsec:charts}.

\begin{theorem}\label{thm:ambient}
There exist smooth symmetric covariant two-tensors $H,Q$ on $P$, both vanishing on vertical arguments for $\pi$, whose longitudinal restrictions along each $c_{u,z}$ satisfy
\begin{equation}\label{eq:ambientrestriction}
H=S,\qquad Q=Q_C+\begin{pmatrix}B_*(\rho)&0\\0&0\end{pmatrix}.
\end{equation}
In particular $H,\partial_\varphi H$ satisfy \eqref{eq:codazzi} on these cylinders, and, for a common $\gamma>0$,
\begin{equation}\label{eq:ambientgain}
\Lop(Q)-\tfrac14\det(\partial_\varphi H)\ge\gamma
\end{equation}
there, including both end circles. The tensors are independent of $\varepsilon,r_0$.
\end{theorem}
\begin{proof}[Construction on the regular part]
Let $(p,q)$ satisfy $p\ne\pm q$. The ordered pair determines the unit vectors
\[
m=\frac{p+q}{|p+q|},\qquad N=\frac{p\times q}{|p\times q|},\qquad
\rho=\frac{\arccos\ip pq}{2h}.
\]
Take $u$ sending $(-i,j)$ to $(m,N)$ by quaternion conjugation. There are exactly two such lifts, differing by the central sign. For a point of $P$ over $(p,q)$ there is a unique phase $z$ relative to the pair of Hopf lifts $uJ(-h\rho/2),uJ(h\rho/2)$; this follows from the quotient description \eqref{eq:torusaction}. Changing $u$ to $-u$ changes the phase by $(-1)^{a+b}$. The boundary primitives of Section~\ref{subsec:primitives} are invariant under this change (the weights are $4,8$, and the transformations $U_{\sigma,d}(-u)=e^{idc_\sigma\pi}U_{\sigma,d}(u)$ are trivial). Consequently all the operations of Section~\ref{sec:cylinder} are unchanged. Local smoothness follows by lifting rotations locally through the double covering $\Sp(1)\to SO(3)$ and by using the local sections of the Hopf bundles.

For $X=(X_1,X_2)\in T_{(p,q)}B$ set
\begin{equation}\label{eq:lambda}
\lambda_x(X)=\tfrac14(\ip{N\times p}{X_1}+\ip{N\times q}{X_2}),\qquad
\lambda_\rho(X)=\frac{\ip{N\times q}{X_2}-\ip{N\times p}{X_1}}{2h}.
\end{equation}
On the longitudinal frame $(\partial_x,\partial_\rho)$, these functionals are the dual coordinate functionals, since the base vectors are $(2N\times p,2N\times q)$ and $(-hN\times p,hN\times q)$. Define
\begin{equation}\label{eq:Hreg}
\begin{split}
H_{\mathrm{reg}}(X,Y)={}&S_{11}\lambda_x(X)\lambda_x(Y)+S_{22}\lambda_\rho(X)\lambda_\rho(Y)\\
&+S_{12}(\lambda_x(X)\lambda_\rho(Y)+\lambda_\rho(X)\lambda_x(Y)),
\end{split}
\end{equation}
where the coefficients are evaluated at $(0,\rho)$ with parameter $(u,z)$. Define $Q_{\mathrm{reg}}$ in the same way using the diagonal $Q_C$. On $P$ these expressions act on vectors through $\dd\pi$; their coefficients can depend on the point in the fiber. On a regular cylinder, shifting $x$ is equivalent to replacing $u$ by $uJ(x)$, since the right $J$ factors commute. The interpolation and redistribution commute with this angular translation. Thus \eqref{eq:Hreg} has the required restriction along the entire regular cylinder, and likewise $Q_{\mathrm{reg}}$. Since $Q_C$ vanishes on a common neighborhood of each end, $Q_{\mathrm{reg}}$ extends by zero to a smooth tensor on all of $P$.

The correction of Lemma~\ref{lem:repair} is a tensor on the base itself. Let $w=\pi/R_c=2h$ and $\beta(X)=p\times X_1+q\times X_2$. Set
\begin{equation}\label{eq:Qbasic}
Q_{\mathrm{basic}}(X,Y)=-\frac{\kappa}{16w^2}P_6(1-\langle p,q\rangle^2)\ip{\beta(X)}{\beta(Y)}.
\end{equation}
This formula is smooth across both spheres. On the cylinder $\beta(\partial_x)=4N$, $\beta(\partial_\rho)=0$, and $1-\ip pq^2=\sin^2(2h\rho)$. It follows that its only nonzero longitudinal entry is $B_*(\rho)$. Take $Q=Q_{\mathrm{reg}}+Q_{\mathrm{basic}}$. The extension of $H$ is proved next.
\end{proof}

\begin{lemma}[Extension near the end spheres]\label{lem:collarextension}
For each $\sigma=+1,-1$ there is a smooth ambient tensor $H_\sigma$ defined over $\{\ip p{\sigma q}>\cos(\pi/6)\}$, whose longitudinal restriction agrees with the prescribed collar formula \eqref{eq:collar} (with the scaled second boundary primitive $Tg_i$).
\end{lemma}
\begin{proof}
Write $q'=\sigma q$. Define
\begin{equation}\label{eq:xi}
m=\frac{p+q'}{|p+q'|},\quad v=\frac{q'-p}{|p+q'|},\quad
\xi=\frac1h\left(\int_0^1\frac{\dd t_0}{1+t_0^2|v|^2}\right)m\times v.
\end{equation}
All these expressions are smooth on the stated neighborhood, including at $q'=p$. On a regular cylinder write $e=0$ for the first end and $e=R_c$ for the second. Its signed half-angle from $p$ to $q'$ is $h(\rho-e)$: for the second end subtract $\pi$ from the oriented separation $2h\rho$. Hence $v$ is the tangent of that half-angle times the unit vector in the oriented equator perpendicular to $m$, and the integral equals $\arctan|v|/|v|$ with its smooth value at zero. It follows that $\xi=(\rho-e)N$. The product rather than the unit direction of $\xi$ is well defined at the end.

Next we compare the phase with that at the end sphere. For unit imaginary vectors $v_0,m_0$ that are not antipodal, set
\[
r(v_0,m_0)=\frac{1-m_0v_0}{\sqrt{2(1+\ip{v_0}{m_0})}}.
\]
This is the unit quaternion for the shortest rotation sending $v_0$ to $m_0$: its numerator satisfies $(1-m_0v_0)v_0=m_0(1-m_0v_0)$ and has the displayed norm. Multiplying the two Hopf lifts on the left by $r(p,m)$ and $r(q,\sigma m)$, leaving $z$ unchanged, defines a smooth map from the collar into the restriction over the end sphere. The rotations depend only on the base points and commute with the right changes of Hopf representatives, which proves that this map is well defined on $P$. On the cylinder the resulting pair of quaternion lifts is $(uJ(x),uJ(x))$ on the first collar, and $(uJ(x-\pi/4),uJ(x+\pi/4))$ on the second, by the shortest-arc formula. This also follows directly by substituting the angles in \eqref{eq:cylinder}.

On the first and second ends, respectively, use representatives
\[(q_c,q_c,z_c),\qquad(q_c,q_cJ(\pi/2),z_c).\] Such representatives can be chosen smoothly locally using a Hopf section. With $i=0,1$ indexing the ends, the ambiguity is $q_c\mapsto q_c I(\alpha)$, $z_c\mapsto e^{-ic_i\alpha}z_c$. Use the smooth auxiliary path $C(v_0)=(1+v_0\xi)/\sqrt{1+v_0^2|\xi|^2}$ of unit quaternions and set
\[
f(v_0)=\tfrac14\Imm(z_c^4U_{i,4}(C(v_0)q_c)),\qquad
 g(v_0)=\tfrac18\Imm(z_c^8U_{i,8}(C(v_0)q_c)).
\]
The equivariance in Theorem~\ref{thm:lifts} makes these independent of the chosen representative. Define
\begin{equation}\label{eq:coeffcollar}
c_{11}=f(0)+Tg'(0)-\tfrac12 f''(0),\quad
c_{12}=Tg(0)-f'(0),\quad c_{22}=-f(0).
\end{equation}
They are smooth because they are derivatives of smooth functions evaluated at a fixed parameter. On a regular cylinder, $C(v_0)q_c=q_cJ(\arctan(v_0(\rho-e)))$. The first derivative of the angular argument at zero is $\rho-e$ and the second derivative is zero. Consequently \eqref{eq:coeffcollar} agrees with the polynomial collar formula \eqref{eq:collar}; the derivatives there are with respect to the angular coordinate $x$.

It remains to define the bilinear form without making an ill-defined choice of $N$. For nonzero $d$, let $R_d$ be orthogonal reflection in $d^\perp$, namely $R_dX=X-2\ip dX d/|d|^2$. If $d=p+m$, then $R_dp=-m$ and, for $N\perp p,m$, $R_d(N\times p)=N\times m$, by the cross-product transformation under a reflection. For $X\in T_{(p,q)}B$ put
\[
\begin{aligned}X'_1&=R_{p+m}X_1,&X'_2&=R_{q'+m}(\sigma X_2),\\S_0(X)&=\tfrac14(X'_1+X'_2),&T_0(X)&=\tfrac1{2h}(X'_2-X'_1).\end{aligned}
\]
Both transported vectors lie in $T_mS^2$. The full collar tensor is
\begin{equation}\label{eq:Hcollar}
\begin{split}
H_\sigma(X,Y)={}&c_{11}\ip{S_0(X)}{S_0(Y)}+c_{22}\ip{T_0(X)}{T_0(Y)}\\
&+c_{12}(\ip{S_0(X)}{T_0(Y)}+\ip{T_0(X)}{S_0(Y)}).
\end{split}
\end{equation}
The denominators are nonzero and bounded away from zero in the specified neighborhood. On a regular longitudinal frame, reflection sends $N\times p$ and $N\times q'$ to $N\times m$. Therefore $S_0(\partial_x)=T_0(\partial_\rho)=N\times m$, and $S_0(\partial_\rho)=T_0(\partial_x)=0$. The norm of $N\times m$ is one, so \eqref{eq:Hcollar} gives exactly the desired longitudinal coefficients. At the ends the formula remains smooth and invariant under the phase ambiguity without choosing $N$. This proves the lemma.
\end{proof}

\begin{proof}[Completion of the proof of Theorem~\ref{thm:ambient}]
Choose a smooth function $\chi_*$ of the inner product that is zero on $[-1,c]$ and one on $[d_*,1]$, with $\cos(\pi/6)<c<d_*<1$. Put
\begin{align*}
H={}&\chi_*(\ip pq)H_++\chi_*(-\ip pq)H_-\\
&+(1-\chi_*(\ip pq)-\chi_*(-\ip pq))H_{\mathrm{reg}}.
\end{align*}
Each term is defined on a neighborhood of its support and extended by zero as necessary. The first two supports are disjoint, and the third avoids both singular strata. Where a collar term is used the cylinder lies in $\rho<R_c/6$ or $\rho>5R_c/6$, so its longitudinal restriction is precisely $S$ by Lemma~\ref{lem:collarextension}. We require only equality on longitudinal directions, not equality of the entire ambient tensors on their overlaps. This gives a smooth tensor on $P$. For each fixed $u$, work in the genuine local charts of Section~\ref{subsec:charts}, which extend in $\rho$ across either end. The longitudinal coefficients of the smooth ambient tensor and the prescribed cylinder coefficients coincide on the interior for every $x$ and phase. All their derivatives in $x,\rho,\varphi$ therefore agree there and, by continuity, at the end approached from the interior. This proves the required identities at the ends for each choice of the equator, without differentiating a singular choice of its normal. For $Q$ the result was proved above. Corollary~\ref{cor:cylinder} and Lemma~\ref{lem:repair} give \eqref{eq:ambientgain}. Every choice has depended only on $a,b,t$.
\end{proof}

The global smoothness is the reason for using the signed vector in \eqref{eq:xi} and the transported vectors in \eqref{eq:Hcollar}. With the ambient tensors now constructed, all terms of the curvature formula in Section~\ref{sec:variation}, including transverse derivatives, are defined. The next section uses them to prove positivity on every tangent two-plane.

%% file: sections/08-positivity.tex
\section{Positivity of the deformed metric}\label{sec:positivity}
We now combine the tensors of Theorem~\ref{thm:ambient} with the curvature formula of Section~\ref{sec:variation}. We first obtain a large positive second-order coefficient along the zero planes. To prove positivity for planes near them we then need two estimates: the first variation must grow at most linearly with the deviation of the plane from an equatorial plane, with a constant independent of the fiber scale, and the original curvature must control the square of this deviation. The latter is proved in the horizontal lift space, without a smoothness hypothesis on the full zero-plane locus.

\begin{proposition}\label{prop:center}
For fixed $a,b,t$ there is $M\ge0$, independent of $\varepsilon$, such that the coefficient of $s^2$ in $R_{1221}(g_s)$ at every equatorial point is at least $\gamma\varepsilon^{-2}-M$, with $\gamma>0$ from Theorem~\ref{thm:ambient}. The first-order coefficient is zero.
\end{proposition}
\begin{proof}
By \eqref{eq:coefficient} and \eqref{eq:ambientgain} the leading term is at least $\gamma\varepsilon^{-2}$. The other two terms involve $B(0),H,\theta_t,\beta_t$, independent of $\varepsilon$. These are smooth and the equatorial chart family has compact parameter set $u\in G,z\in S^1,x\in\R/(2\pi\Z),\rho\in[0,R_c]$. Its horizontal frame is nonsingular, including at the end strata. Thus the remaining terms have uniformly bounded absolute values. Lemma~\ref{lem:exact} proves the assertion about the first-order coefficient.
\end{proof}

\subsection{The first variation in nearby directions}\label{subsec:transverse}
We will record the four horizontal coordinates and the vertical momentum of a tangent vector, rather than its coefficient along $e_0$. Thus a stored vector $(v_1,\ldots,v_4,m)$ represents $\sum_{i=1}^4v_i e_i+(m/\ell)e_0$. This convention is dictated by \eqref{eq:push}: the momentum is controlled directly by the product lift, while the coefficient $m/\ell$ could grow as the fiber scale tends to zero.

For fixed $u,x,\rho,z$ consider tuples consisting of a base point in the adapted chart, two stored vectors, and the chart parameters. A center tuple $w_0$ has $l_1=l_2=0$ and stored vectors
\begin{equation}\label{eq:centerflag}
\begin{gathered}(c_L,-d_L,0,0,0),\quad (c_L,d_L,0,0,0),\\c_L=\tfrac14L(1+2t),\quad d_L=L/(2h),\quad 1\le L\le2.\end{gathered}
\end{equation}
These span the longitudinal plane; their determinant relative to its coordinate frame is $2c_Ld_L$, bounded above and away from zero. The choice of this normalization will be explained in Lemma~\ref{lem:graph}. For a tuple $w$ with the same $u,x,\rho,z$ but possibly different latitudes and stored-vector coordinates, let $|w-w_0|$ be the Euclidean norm of the differences of those coordinates. We restrict $|l_i|\le\pi/6$ and use a compact box for the stored coordinates containing the closed unit neighborhoods of the centers. Write $R_s(w)$ for the curvature numerator of the two represented vectors with respect to $g_s$.

\begin{proposition}[First variation independent of the fiber scale to leading order]\label{prop:transverse}
There exists $C\ge0$, depending on $a,b,t,H,Q$ but not on $\varepsilon$, such that for each fixed $\varepsilon$ there is $M_\varepsilon\ge0$ with
\begin{equation}\label{eq:transverse}
\left|\left.\frac{\partial R_s(w)}{\partial s}\right|_{s=0}\right|\le Cd+M_\varepsilon d^2
\quad\text{if } |w-w_0|\le d\le1.
\end{equation}
The same constants work for the whole compact family of centers, with $w$ in the chart box specified above.
\end{proposition}
\begin{proof}
Use a prime for the $s$-derivative at zero, reserving a dot for the phase derivative. In \eqref{eq:C1}, $C'_{ijk}=C^H_{ijk}$ is independent of $\varepsilon$; in \eqref{eq:C2}, the variations are $\pm\dot H_{ij}/2$; those in \eqref{eq:C3} vanish. Also $(B^{-1})'=-B(0)^{-1}HB(0)^{-1}$ and $(\ell^{-1})'=0$. We first examine the possible large inverse powers of $\ell$ in the differentiated curvature formula.

\emph{Four horizontal indices.} The differentiated derivative and horizontal-product terms of \eqref{eq:Rfull} are independent of $\varepsilon$. In each differentiated vertical product the inverse entry $\ell^{-1}$ is multiplied by one background factor $C_{ij0}=-\ell\Omega_{ij}/2$ and one derivative factor $-\dot H_{ij}/2$. Thus the factor $\ell$ cancels. The bracket term involves $C'_{0kl}=\dot H_{kl}/2$. Consequently all four-horizontal components of the first variation are smooth functions independent of $\varepsilon$ throughout the chart. When all four indices are longitudinal, their values vanish at the equator by Proposition~\ref{prop:center} and the algebraic symmetries of the curvature tensor. Hence they are bounded by a constant times the latitude distance from the equator, uniformly in the compact chart family.

\emph{One vertical index and three longitudinal indices at a center.} Using the pair symmetries, it suffices to examine $R'_{ijk0}/\ell$ with $i,j,k\in\{1,2\}$. These symmetries hold for the derivative of the lowered curvature tensor because they hold for every $s$. In \eqref{eq:Rfull} the derivative terms of $R'_{ijk0}$ are $-\tfrac12(\partial_i\dot H_{jk}-\partial_j\dot H_{ik})$ at the equator, and vanish by the Codazzi equation for $\dot H$. The bracket coefficient is zero. In the horizontal products the background $C_{ikm},C_{jkm}$ with $m$ horizontal vanish; the remaining differentiated factors multiply $C_{j0n}$ or $C_{i0n}$, each a multiple of $\ell$ at $s=0$. Division by $\ell$ therefore leaves a bound independent of $\varepsilon$. In the vertical products the background $C_{ik0},C_{jk0}$ vanish. The remaining terms after division by $\ell$ are multiples of $(\partial_i\ell)/\ell^2$ and $(\partial_j\ell)/\ell^2$, which equal $-\partial_i\beta_t$ and $-\partial_j\beta_t$ by \eqref{eq:ell}. Thus the one-vertical components in stored coordinates have uniformly bounded values at centers, independent of $\varepsilon$.

For a component with $v$ vertical indices, the coefficient in stored coordinates is $\ell^{-v}R'_{ijkl}$ because $\ell$ does not depend on $s$. For fixed $\varepsilon$ these coefficients are smooth with bounded first derivatives on the compact chart box. Expand the numerator as the sum of products of four stored entries and the corresponding coefficients. Every entry with index outside $\{1,2\}$ has magnitude at most $d$ since its center entry is zero. Other entries are uniformly bounded. Terms with no such index are at most a constant times $d$ by the four-horizontal calculation. Terms with exactly one transverse horizontal index also have that bound. Terms with exactly one vertical index are bounded by a constant times $d$ using the center coefficient bound, plus $M'_\varepsilon d^2$ by the first derivative bound for the difference from the center. Terms with at least two indices outside $\{1,2\}$ are at most a constant depending on $\varepsilon$ times $d^2$. There are finitely many terms (at most $5^4$). Summation proves \eqref{eq:transverse}. In particular the coefficient of $d$ is independent of $\varepsilon$; the quadratic remainder is allowed to depend on it.
\end{proof}

\subsection{Normalization of nearly flat planes}\label{subsec:graph}
We next relate the deviation in \eqref{eq:transverse} to the background curvature. We do not assume that the family of zero planes forms a smooth submanifold in the Grassmannian, since at the diagonal and antidiagonal its parametrization changes. Instead we choose a basis for a nearly flat plane in the product lift coordinates. The estimate below is uniform in the fiber scale once a plane has been put into this form.

\begin{lemma}[Graph normalization and the curvature estimate]\label{lem:graph}
Fix $ab\ne0$ and $t>0$. There is $K\ge1$, independent of $r_0$, with the following property. For each fixed $r_0>0$ and every sufficiently small $\eta>0$, there is $\tau>0$ such that every horizontal pair Euclidean orthonormal in $(U,V_2,Z)$ and satisfying $\mathcal P<\tau$ admits a change of basis to a graph pair
\begin{equation}\label{eq:graph}
U_1=n+A_1,\quad V_1=B_1,\quad U_2=C_1,\quad V_2=n+D_1,
\end{equation}
where $n$ is unit, $A_1,B_1,C_1,D_1\perp n$, and $L=|n+A_1|\in[1,2]$. Here the subscript $1$ or $2$ on $U_i,V_i$ indexes the two vectors, with $U_i,V_i$ the two group velocities of vector $i$. For the new pair write $E=\mathcal E$ as in \eqref{eq:oneillquotient}. Then $0\le E<\eta$ and in an adapted equatorial chart with axis $N=(n+A_1)/L$ its tuple $w$ satisfies
\begin{equation}\label{eq:graphbound}
|w-w_0|^2\le KE
\end{equation}
for a center tuple of the form \eqref{eq:centerflag}. The same $K$ works for all sufficiently small $\eta$.
\end{lemma}
\begin{proof}
Fix $r_0,t$ first. The normalized horizontal pairs over $p,q\in S^2$ form a compact set: the constraints \eqref{eq:horizontal} are closed and the normalized components belong to a compact Stiefel manifold; $W$ is determined by the other components. If $\mathcal P=0$, Lemma~\ref{lem:zeros} supplies a graph basis for some $n$. On any basis of the given zero plane, the matrix of the two linear forms $\ip nU,\ip n{V_2}$ is invertible. This remains true in a neighborhood for that fixed $n$, and multiplying the pair by the inverse of this two-by-two matrix gives \eqref{eq:graph} continuously on that neighborhood. At a zero pair $L=1$ and $E=0$. Thus compactness gives $\tau>0$ such that all pairs with $\mathcal P<\tau$ admit such a graph basis with $L\le2$ and $E<\eta$. Otherwise a sequence with $\mathcal P\to0$ and no admissible choice would have a limit at a zero pair, and its fixed $n$ would give admissible choices nearby. This part does not assert uniformity of $\tau$ in $r_0$.

Now consider a graph pair. The perpendicular-to-$n$ components of $U_1\times U_2$ and $V_1\times V_2$ have norms $|C_1|$ and $|B_1|$. Since $W_i=-t(U_i+V_i)$, the corresponding perpendicular component of $W_1\times W_2$ has norm $t^2|C_1+D_1-A_1-B_1|$. Inserting these in \eqref{eq:productenergy}, and using \eqref{eq:oneillquotient}, gives
\begin{equation}\label{eq:defectenergy}
E\ge\frac{\min(1,t^3)}{16}(|B_1|^2+|C_1|^2+|D_1-A_1|^2).
\end{equation}
Indeed $|D_1-A_1|^2\le3(|C_1+D_1-A_1-B_1|^2+|C_1|^2+|B_1|^2)$ and the coefficient $1/4$ in \eqref{eq:productenergy} gives the stated factor.

The constraints involving $V_1$ and $U_2$ imply
\[
|r_0^2 Z_1|\le2|B_1|/|b|,\qquad |r_0^2 Z_2|\le2|C_1|/|a|.
\]
Since $U_1=LN$ and $V_2=LN+(D_1-A_1)$, the other two constraints give
\[
|\ip pN|\le\frac{|a|}{2L}|r_0^2Z_1|,\qquad
|\ip qN|\le\frac{|b|}{2L}|r_0^2Z_2|+\frac{|D_1-A_1|}{L}.
\]
By \eqref{eq:defectenergy} the squares of all these quantities are bounded by a common multiple of $E$ depending only on $a,b,t$. For small enough $\eta$ the two inner products have absolute value at most $1/2$. This gives well-defined latitudes $l_1,l_2\in[-\pi/6,\pi/6]$ and $|l_i|\le2|\ip{p_i}N|$.

If necessary reverse $n$ and both graph basis vectors so that the oriented angle $\alpha$ from the normalized equatorial projection of $p$ to that of $q$ is in $[0,\pi]$. This preserves the graph form, $L$ and $E$. Use a quaternion $u$ sending $(-i,j)$ to the midpoint of the chosen equatorial arc and its normal $N$. At antipodal projected points take the oriented half-circle, and at coincident projected points use that point as midpoint. Put $x=0,\rho=\alpha/(2h)$ and choose the residual phase $z$ of the actual bundle point in this chart. These choices give a genuine adapted chart for $p,q$ at the latitudes specified above.

By \eqref{eq:push}, the base velocities of the graph pair are
\begin{align*}
&\big(L(1+t)N\times p+tB_1\times p,\ LtN\times q+(1+t)B_1\times q\big),\\
&\big(LtN\times p+((1+t)C_1+t(D_1-A_1))\times p,\\
&\hspace{35mm}L(1+t)N\times q+(tC_1+(1+t)(D_1-A_1))\times q\big).
\end{align*}
Subtract the pair obtained by retaining only the displayed multiples of $LN$. Its longitudinal coefficients at the actual latitudes are exactly $(c_L,-d_L)$ and $(c_L,d_L)$ from \eqref{eq:centerflag}: in the first factor the longitude derivative is $2N\times p$, in the second it is $2N\times q$, and the change to $(x,\rho)$ is the linear transformation in \eqref{eq:chart}. There are no latitude components in this reference pair. The inverse coordinate frame has bounded norm on $|l_i|\le\pi/6$ independently of $r_0$, since the original longitude and latitude directions are orthogonal with norms bounded above and away from zero. Thus the four horizontal coordinate differences are bounded by a constant depending on $t$ times $|B_1|+|C_1|+|D_1-A_1|$. The stored momenta are $r_0^2 Z_i$ by \eqref{eq:push}, and their reference values are zero. Combining these estimates with the latitude bounds and \eqref{eq:defectenergy} gives \eqref{eq:graphbound} after enlarging $K$. Only the initial threshold $\tau$ was allowed to depend on $r_0$.
\end{proof}

\subsection{Choice of the parameters and completion of the proof}
We can now choose $\varepsilon$ and then $s$. The essential point of the two preceding estimates is that the constants in front of $d$ and $d^2$ in the leading terms are independent of $\varepsilon$, whereas the positive second-order coefficient at the centers increases as $\varepsilon$ decreases.

\begin{theorem}[Deformation of the Cheeger quotient]\label{thm:deform}
Let $ab\ne0$ and fix $t>0$. There are smooth tensors $H,Q$ independent of $\varepsilon$ such that, for every sufficiently small $\varepsilon>0$ with $\varepsilon^{-2}>(a^2+b^2)/4$, there exists $s_0>0$ for which \eqref{eq:deform} is a metric of strictly positive sectional curvature for all $0<|s|<s_0$. In particular the metric $g_0$ with these parameters is in the $C^\infty$-closure of the positively curved metrics.
\end{theorem}
\begin{proof}
Choose the tensors and $\gamma$ by Theorem~\ref{thm:ambient}; let $C,K$ be the constants of Proposition~\ref{prop:transverse} and Lemma~\ref{lem:graph}. At a center tuple $w_0$ the coefficient of $s^2$ in $R_s(w_0)$ is $(2c_Ld_L)^2$ times the corresponding coefficient in $R_{1221}(g_s)$, by the alternating-pair curvature symmetries. The determinant factor is bounded above and away from zero. By Proposition~\ref{prop:center} the resulting coefficient tends uniformly to $+\infty$ as $\varepsilon\downarrow0$. There is consequently $\varepsilon_0>0$, depending only on the already fixed data, such that for every $0<\varepsilon<\varepsilon_0$ the center coefficient is at least $KC^2+2$ and $\varepsilon^{-2}>(a^2+b^2)/4$. Fix any such $\varepsilon$ and determine $r_0>0$ by \eqref{eq:epsradius}. All further choices may depend on this fixed $\varepsilon$.

First take a common interval in which the metrics are positive definite. Taylor's formula gives in the compact chart family
\begin{equation}\label{eq:taylor}
\begin{split}
R_s(w)&=R_0(w)+sA(w)+s^2 B(s,w),\\
A(w)&=\left.\partial_s R_s(w)\right|_{s=0},\\
B(s,w)&=\int_0^1(1-v)\partial_s^2 R_{vs}(w)\dd v,
\end{split}
\end{equation}
where the last derivative denotes the second derivative of the curvature numerator evaluated at parameter $vs$. The remainder coefficient is continuous also at $s=0$. By compactness of the centers, in a common neighborhood and a common interval in $s$ we have $B(s,w)\ge KC^2+1$. Choose $\eta$ small enough for Lemma~\ref{lem:graph}, with $K\eta\le1$ and $\sqrt{K\eta}$ within that neighborhood and its chart box. Let $\tau$ be the resulting graph threshold. For any normalized horizontal pair with $\mathcal P<\tau$, use its graph basis and put $E=R_0(w)$ and $d=\sqrt{KE}$. Then $|w-w_0|\le d$ and \eqref{eq:transverse} gives $|A(w)|\le Cd+M_\varepsilon d^2$. Decrease the common interval in $s$ to ensure $|s|M_\varepsilon\le1/(2K)$. For all such tuples,
\begin{align*}
R_s(w)&\ge E-C|s|d-|s|M_\varepsilon d^2+(KC^2+1)s^2\\
&\ge d^2/(2K)-C|s|d+(KC^2+1)s^2\\
&\ge d^2/(4K)+s^2=E/4+s^2.
\end{align*}
The last step is $C|s|d\le d^2/(4K)+KC^2s^2$, obtained by completing the square. In particular the numerator is strictly positive for nonzero $s$, including at both end strata. If $(X',Y')=(AX+BY,CX+DY)$ is a change of basis, multilinearity and alternation in each curvature pair give
\[
R(X',Y',Y',X')=(AD-BC)^2R(X,Y,Y,X).
\]
Since the graph normalization is invertible, positivity holds on the original pair as well.

\begin{figure}[ht]
\centering
\begin{tikzpicture}[scale=.90,>=Latex,every node/.style={font=\small}]
\draw[->] (-.25,0)--(5.5,0) node[right]{$d$};\draw[->] (0,-1.0)--(0,2.4) node[above]{$R$};
\draw[gray,dashed,domain=0:3,smooth] plot(\x,{.25*\x*\x}) node[right]{$R_0$};
\draw[domain=0:3.4,smooth] plot(\x,{.32*(\x-1.4)^2-.48}) node[right]{$c<1$};
\draw[thick,domain=0:3.2,smooth] plot(\x,{.32*(\x-1.4)^2+.38}) node[right]{$c>1$};
\draw[dotted] (1.4,-.48)--(1.4,.38);\fill (1.4,.38) circle(1.7pt);\fill (1.4,-.48) circle(1.7pt);
\end{tikzpicture}
\caption{The scalar model $d^2-2sd+cs^2$ for the curvature estimate. Positivity at $d=0$ does not suffice; a sufficiently large second-order coefficient is needed to control the shifted minimum.}\label{fig:transverse}
\end{figure}
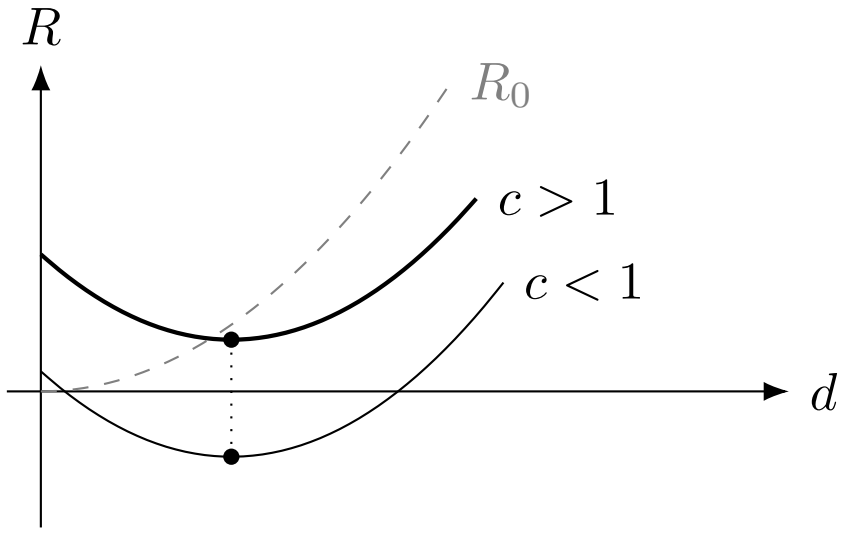

For the complementary pairs $\mathcal P\ge\tau$, the background numerator is at least $\tau$ by \eqref{eq:oneillquotient}. The family of all horizontal pairs normalized in $(U,V_2,Z)$, together with representatives in the compact product quotient construction, is compact for fixed $r_0,t$. The numerator of $g_s$ converges uniformly to that of $g_0$ there because the ambient tensors are smooth and $g_s\to g_0$ smoothly. Decrease $s_0$ to make the difference less than $\tau/2$. All these pairs then have positive numerator.

Every tangent two-plane on $P$ has a horizontal lift for the product submersion. The Euclidean norm on $(U,V_2,Z)$ is positive definite on that lift space since $W=-t(U+V_2)$. Thus it admits a normalized basis of the kind used above and belongs to one of the two regions. The sectional denominator of $g_s$ is positive, so the positive numerators prove the theorem. Smooth convergence is immediate from \eqref{eq:deform} for fixed $\varepsilon$.
\end{proof}

Theorem~\ref{thm:main} follows by taking any $t>0$, then $\varepsilon$ as in Theorem~\ref{thm:deform}, and finally a nonzero sufficiently small $s$. The stronger conclusion concerning the closure of positive metrics is needed in the next section. In particular no uniform perturbation parameter for varying Chern classes has been asserted.

%% file: sections/09-consequences.tex
\section{Geometric and differential-topological consequences}\label{sec:consequences}
Theorem~\ref{thm:deform} provides a metric construction for every pair of nonzero Chern coefficients. We first use the topology of the family \eqref{eq:family} to deduce Yau's finiteness consequence and the statements about group actions and souls. We then use the stronger approximation property in Theorem~\ref{thm:deform} to establish uniform geometric bounds and collapse.

\subsection{Homotopy types and group actions}
\begin{proof}[Proof of Corollary~\ref{cor:yau}]
For $r>1$ relatively prime to six, \cite[Theorem 1 in the arXiv version, with its integer parameter equal to $1$]{Ot1} gives the simple and tangential homotopy equivalences of the $M_k$ in \eqref{eq:family} and their pairwise distinct homeomorphism types. The fundamental group is $\Z/r$ by Lemma~\ref{lem:cover}. Both Chern coefficients are nonzero for every $k\ge0$, so Theorem~\ref{thm:main} gives a positively curved metric on every $M_k$. Pairwise non-homeomorphic smooth manifolds are pairwise non-diffeomorphic. This is a negative answer to the finiteness question of \cite[Problem 11]{Yau93}, as formulated also in the introduction to \cite{KPT}. No common bound on the positive lower curvature is needed for this implication.
\end{proof}

\begin{proof}[Proof of Corollary~\ref{cor:actionsintro}]
By Lemma~\ref{lem:cover} the universal cover of $M_k$ is diffeomorphic to $S^2\times S^3$, with bundle description $L^{1,1+kr}$. Its deck group is the order-$r$ subgroup of its principal circle action; the map to $M_k$ is given fiberwise by $z\mapsto z^r$. Each deck transformation is smoothly isotopic to the identity through this circle action. Pulling back a positively curved metric from $M_k$ gives a positively curved metric invariant under the deck group. Transport the action and metric to $S^2\times S^3$ by the diffeomorphism of Lemma~\ref{lem:cover}. If two such actions were topologically equivalent (even allowing automorphisms of $\Z/r$), an equivariant homeomorphism would descend to a homeomorphism of their orbit spaces $M_k,M_j$. This contradicts Corollary~\ref{cor:yau} for $k\ne j$.
\end{proof}

\begin{corollary}\label{cor:s2s3}
The manifold $S^2\times S^3$ admits positive sectional curvature.
\end{corollary}
\begin{proof}
Apply Theorem~\ref{thm:main} to $L^{1,1}$ and use Lemma~\ref{lem:cover}.
\end{proof}

\subsection{Positive sectional curvature on souls}
By \cite[Corollary 19]{Ot2}, the homotopy equivalences of $M_k$ to $M_0$ may be chosen simple with trivial normal invariant. The stable diffeomorphisms of \cite[Remark 17 of the arXiv version]{Ot1} identify $N=L^{r,r}\times\R^3$ with every $M_k\times\R^3$. We use these established topological statements directly; the underlying surgery methods are those of \cite{Kreck,Wall}.

\begin{proof}[First part of Corollary~\ref{cor:soulsintro}]
Fix diffeomorphisms $\Phi_k:N\to M_k\times\R^3$ and choose positively curved metrics $g_k$ on $M_k$ by Theorem~\ref{thm:main}. Define
\[
h_k=\Phi_k^*(g_k\oplus g_{\mathrm{eucl}}).
\]
These are complete metrics of nonnegative sectional curvature. In the product the submanifold $M_k\times\{0\}$ is compact, totally geodesic and totally convex, and its normal exponential map identifies its trivial normal bundle with the product. It is a soul in the sense of Cheeger and Gromoll \cite{CG}. Its inverse image under $\Phi_k$ is consequently a soul for $h_k$, with induced metric $g_k$ of positive sectional curvature and trivial rank-three normal bundle. Since the souls are diffeomorphic to the corresponding $M_k$, they are pairwise non-homeomorphic. The assertion about uniform bounds follows below from Theorem~\ref{thm:quantintro}.
\end{proof}
This conclusion concerns intrinsic positive curvature of the souls, not strict positivity of curvature of the complete ambient metrics. Infinite families of non-homeomorphic souls in the nonnegative setting were constructed in \cite{Bel,KPT,BKS,Ot1,Ot2}. Pairs with positively curved non-homeomorphic souls occur in \cite{GAZ}. Here the new feature is the requirement of strict positive intrinsic curvature for infinitely many such souls of codimension three with trivial normal bundle on one open manifold.

\begin{corollary}\label{cor:moduli}
For the uniform smooth topology on complete metrics of nonnegative sectional curvature on $N$, the metrics $h_k$ lie in pairwise different connected components of the moduli space.
\end{corollary}
\begin{proof}
By \cite[Theorem 1.5(iii)]{BKS}, the diffeomorphism type of the pair consisting of the ambient manifold and its soul is constant on each connected component of the moduli space with this topology. Since the souls of the metrics $h_k$ are pairwise non-homeomorphic, the corresponding pairs cannot be diffeomorphic. Hence the metrics represent distinct connected components. This does not assert an analogous conclusion in the compact-open smooth topology.
\end{proof}

\subsection{Uniform bounds for the actual initial metrics}\label{subsec:quantbounds}
Existence of a positively curved metric alone would not give the quantitative strengthening of Yau's problem. We need estimates for the initial Cheeger quotients of Theorem~\ref{thm:deform}, with constants independent of the Chern class. We derive these estimates before choosing the approximation by strictly positive metrics.

\begin{proposition}\label{prop:uniformbounds}
For $ab\ne0$, $0<t\le1$ and $0<\varepsilon<2/\sqrt{a^2+b^2}$ let $g_0$ be the metric of \eqref{eq:blocks} with $r_0$ determined by \eqref{eq:epsradius}. Put $D_B=\diam(B,g_B)$ and $V_B=\vol(B,g_B)$. Then
\begin{align}
0\le\sec_{g_0}&\le37,\qquad \diam(P,g_0)\le D_B+\pi\varepsilon,\label{eq:uniform1}\\
\vol(P,g_0)&\le2\pi\varepsilon V_B,\qquad
\dGH((P,g_0),(B,g_B))\le\tfrac12\{\pi\varepsilon+t(D_B+\pi\varepsilon)\}.
\label{eq:uniform2}
\end{align}
All bounds are independent of $a,b,t,r_0$ in this range.
\end{proposition}
\begin{proof}
For curvature, take orthonormal horizontal lifts $X,Y$ in the product. Then $|U|,|V_2|\le1$, $|W|\le\sqrt t$, and similarly for the second lift. The ambient product has sectional curvature at most $1/4$. For an actual unit vertical vector in \eqref{eq:bracketfunctional}, the group velocities are $(-2pf_1+\xi,-2qf_2+\xi,\xi)$, and the circle velocity is $-af_1-bf_2$. Thus $|\xi|\le\sqrt t\le1$ and $|2pf_1-\xi|,|2qf_2-\xi|\le1$. In particular $|2pf_1+\xi|,|2qf_2+\xi|\le3$. Grouping the first two cross product terms of \eqref{eq:bracketfunctional} with the corresponding terms containing $\xi$, we bound the absolute value of the functional by $3+3+t^{-1}\sqrt t\,t\le7$. The estimate uses the length of the actual vertical vector, not a bound for the parameters $f_1,f_2$ in the Lie algebra of the torus. Taking the supremum over unit vertical vectors gives $|J_{X,Y}|\le7$. Equation~\eqref{eq:oneillquotient} gives $0\le\sec_{g_0}\le1/4+3\cdot49/4=37$.

For the remaining estimates compare with the initial metric $g_\varepsilon$ of \eqref{eq:connectionmetric}. The action vector for $|\xi|=1$ has norm at most $\sqrt2$ in $g_\varepsilon$, as its lift to the first two group factors has length $\sqrt2$. Let $K$ denote the action map from $\R^3$ to $T_pP$, and let $K^*$ now denote its dual map on covectors. As in Section~\ref{subsec:blocks}, the Cheeger cometric is $g_\varepsilon^{-1}+tKK^*$; more precisely its quadratic form on a covector $\lambda$ is $g_\varepsilon^{-1}(\lambda,\lambda)+t|K^*\lambda|^2$. The norm bound implies $|K^*\lambda|^2\le2g_\varepsilon^{-1}(\lambda,\lambda)$. Comparison and inversion of the positive definite forms gives
\begin{equation}\label{eq:metriccompare}
(1+2t)^{-1}g_\varepsilon\le g_0\le g_\varepsilon.
\end{equation}
The projection of $g_\varepsilon$ to $B$ is a Riemannian submersion with circle fibers of length $2\pi\varepsilon$. Horizontal lifting of a minimizing geodesic in the base followed by a shortest arc in its endpoint fiber yields
\[
d_B(\pi p,\pi p')\le d_{g_\varepsilon}(p,p')\le d_B(\pi p,\pi p')+\pi\varepsilon.
\]
The diameter is at most $D_B+\pi\varepsilon$, and volume is $2\pi\varepsilon V_B$ by integration along fibers. The upper comparison in \eqref{eq:metriccompare} proves the diameter and volume bounds for $g_0$. By the lower comparison the identity between the two metric spaces has distortion at most $(1-(1+2t)^{-1/2})(D_B+\pi\varepsilon)\le t(D_B+\pi\varepsilon)$. The graph of the projection for $g_\varepsilon$ has distortion at most $\pi\varepsilon$. The correspondence characterization of Gromov--Hausdorff distance \cite[Section 7.3]{BBI} and the triangle inequality give \eqref{eq:uniform2}.
\end{proof}

\subsection{Approximation and collapse}\label{subsec:collapse}
We will use the smooth approximation property in Theorem~\ref{thm:deform} separately for every manifold in the sequence. The following elementary observation makes explicit why no common deformation parameter is needed.
\begin{lemma}\label{lem:approx}
Let $(P_k,g_k^0)$ be a sequence of closed manifolds of fixed dimension and $B_0$ a nonempty compact metric space. Suppose there are constants $C_*,D_*,V_*,A_*>0$ with
\[
\begin{gathered}\sec_{g_k^0}\le C_*,\quad \diam(P_k,g_k^0)\le D_*,\\\vol(P_k,g_k^0)\le V_* /(k+1),\\\dGH((P_k,g_k^0),B_0)\le A_* /(k+1).\end{gathered}
\]
Suppose each $g_k^0$ is in the $C^2$-closure of the smooth positively curved metrics on $P_k$. Then there exist metrics $g_k$ on $P_k$ with $0<\sec_{g_k}\le C_*+1$, $\diam(P_k,g_k)\le D_*+1$, $\vol(P_k,g_k)\le(V_*+1)/(k+1)$ and $\dGH((P_k,g_k),B_0)\le(A_*+1)/(k+1)$.
\end{lemma}
\begin{proof}
For fixed $k$, sectional curvature is continuous in the $C^2$ topology uniformly on the compact bundle of two-planes. Volume and diameter are also continuous: if $(1-\eta)g_k^0\le g\le(1+\eta)g_k^0$ with $0<\eta<1$, lengths change by factors between $\sqrt{1-\eta}$ and $\sqrt{1+\eta}$, and the volume density in dimension $n$ changes by factors between $(1-\eta)^{n/2}$ and $(1+\eta)^{n/2}$. The correspondence given by the identity bounds the Gromov--Hausdorff distance by half the uniform distance distortion. Consequently the approximation assumption allows us to choose a positive metric on each $P_k$ with
\begin{align*}
\sec_{g_k}&\le C_*+(k+1)^{-1},\\\diam(P_k,g_k)&\le\diam(P_k,g_k^0)+(k+1)^{-1},\\\vol(P_k,g_k)&\le\vol(P_k,g_k^0)+(k+1)^{-1},\\\dGH((P_k,g_k),(P_k,g_k^0))&\le(k+1)^{-1}.
\end{align*}
The claims follow by adding the errors, using the triangle inequality for $\dGH$.
\end{proof}

\begin{proof}[Proof of Theorem~\ref{thm:quantintro}]
For the family \eqref{eq:family} choose $t_k=(k+1)^{-1}$. The Chern scale $q_k=r\sqrt{1+(1+kr)^2}$ satisfies $q_k\ge r(k+1)$. For these Chern numbers and $t_k$, choose $\varepsilon_k$ sufficiently small for Theorem~\ref{thm:deform}, with $\varepsilon_k<2/q_k$. Write $g_k^0$ for the resulting initial Cheeger quotient. Proposition~\ref{prop:uniformbounds} gives sectional curvature in $[0,37]$ and diameter at most $D_*=D_B+2\pi/r$. The volume is at most $V_* /(k+1)$ for $V_*=4\pi V_B/r$, and the Gromov--Hausdorff distance to $(B,g_B)$ at most $A_* /(k+1)$ for $A_*=\pi/r+D_*/2$. Theorem~\ref{thm:deform} puts each $g_k^0$ in the smooth closure of the positive metrics on its own manifold. Apply Lemma~\ref{lem:approx} with $C_*=37$. Denote the metrics thus obtained by $\widetilde g_k$. They satisfy $0<\sec_{\widetilde g_k}\le38$, $\diam(M_k,\widetilde g_k)\le D_*+1$, and the volume and Gromov--Hausdorff upper rates with $(B,g_B)$ as limit. Set $g_k=38\widetilde g_k$. The normalization \eqref{eq:boundsintro} holds with $D=\sqrt{38}(D_*+1)$, and the asserted estimates hold with $V=38^{5/2}(V_*+1)$ and $A=\sqrt{38}(A_*+1)$. The limiting metric is $38g_B$.
\end{proof}

\begin{remark}\label{rem:pinching}
The quantitative conclusion gives a strict-positive version of the counterexamples to \cite[Questions 1.1 and 1.3, for $c=0$]{KPT}. The original nonnegative version already follows in dimension five from \cite[Corollary 18 in the arXiv version]{Ot1}. The improved property is that every metric has strictly positive sectional curvature. Each individual closed manifold has a positive minimum of sectional curvature, but there can be no positive common lower bound for this sequence. Otherwise a subsequence would have a positive Alexandrov lower curvature bound, preserved by Gromov--Hausdorff convergence \cite{BBI}, whereas the product of two round spheres has zero mixed sectional curvatures. In particular the minimum curvatures of this sequence tend to zero. The statement does not give a negative answer to the case $c>0$ with a prescribed uniform lower bound in \cite{KPT}; it also does not address the separate simply connected finiteness problem. The displayed $O((k+1)^{-1})$ statements are upper estimates and not claims of asymptotic equivalence.
\end{remark}

\begin{proof}[Completion of the proof of Corollary~\ref{cor:soulsintro}]
Use the normalized metrics of Theorem~\ref{thm:quantintro} in the product construction. The curvature numerator for a plane in $M_k\times\R^3$ is the curvature numerator of its projection to the first factor, since the Euclidean factor and mixed curvature terms are zero. The squared area of the projected pair is at most the full squared area. Consequently $0\le\sec_{h_k}\le1$ on $N$, and the diameter of its soul is at most the common upper bound for $\diam(M_k,g_k)$.
\end{proof}

\begin{corollary}\label{cor:nonhomothetic}
The manifold $S^2\times S^3$ admits infinitely many pairwise non-homothetic positively curved metrics that may be chosen to be invariant under a subsequence of the actions of Corollary~\ref{cor:actionsintro}.
\end{corollary}
\begin{proof}
Pull back the unnormalized metrics $\widetilde g_k$ of Theorem~\ref{thm:quantintro} to the degree-$r$ universal covers. Their volumes are $r\vol(M_k,\widetilde g_k)$ and tend to zero. Their diameters are at least $\diam(M_k,\widetilde g_k)$ since the covering projection is distance nonincreasing and surjective. The latter diameters tend to $D_B>0$ by Gromov--Hausdorff convergence and $|\diam X-\diam Y|\le2\dGH(X,Y)$ for compact metric spaces. Therefore the scale-invariant ratio of volume to the fifth power of diameter tends to zero on the universal covers, and is positive for each metric. Select a subsequence with strictly decreasing values. Metrics with different values of this ratio cannot be homothetic, even after diffeomorphism. Transfer the metrics to $S^2\times S^3$ using Lemma~\ref{lem:cover}; the deck actions remain isometric.
\end{proof}